\documentclass[11pt,a4paper]{amsart}
\usepackage[T1]{fontenc}
\usepackage[utf8]{inputenc}
\usepackage{lmodern,amsmath,amssymb,mathtools}
\usepackage[expansion=false]{microtype}
\usepackage[a4paper,hmargin=24mm,vmargin=24mm,headheight=14pt,headsep=17pt]{geometry}

\usepackage{tikz}
\usetikzlibrary{arrows.meta,calc,patterns}
\usepackage{enumitem,needspace}
\usepackage[unicode,hidelinks]{hyperref}
\hypersetup{pdftitle={Local Parametrizations and Intrinsic Speeds of Moving Hypersurfaces with Boundary},
 pdfauthor={Dieter Bothe and Matthias K\"ohne},
 pdfsubject={Local Parametrizations and Intrinsic Speeds of Moving Hypersurfaces with Boundary}}
\ifdefined\pdfgentounicode
  \input{glyphtounicode}
\fi
\newtheorem{theorem}{Theorem}[section]
\newtheorem{proposition}[theorem]{Proposition}
\newtheorem{lemma}[theorem]{Lemma}
\newtheorem{corollary}[theorem]{Corollary}
\theoremstyle{definition}
\newtheorem{assumption}[theorem]{Assumption}
\theoremstyle{remark}
\newtheorem{example}[theorem]{Example}

\numberwithin{equation}{section}
\setlist[enumerate]{label=\textup{(\roman*)},leftmargin=2.4em,itemsep=2pt,topsep=4pt,parsep=0pt}
\newcommand{\R}{\mathbb R}
\newcommand{\ass}{Assumption~\ref{ass:geometry}}
\newcommand{\M}{\mathcal M}
\newcommand{\LL}{\mathcal L}
\newcommand{\GG}{\mathcal G}
\newcommand{\DD}{\mathcal D}
\newcommand{\eps}{\varepsilon}
\newcommand{\ds}{\partial\Sigma}
\newcommand{\ns}{n_\Sigma}
\newcommand{\Ns}{N_{\partial\Sigma}}
\newcommand{\Vs}{V_\Sigma}
\newcommand{\Ws}{W_{\partial\Sigma}}
\newcommand{\nwall}{n_H}
\newcommand{\Nwall}{N_{\partial\Sigma}^{H}}
\newcommand{\Vwall}{V_{\partial\Sigma}^{H}}
\newcommand{\hs}{\widehat\sigma}
\newcommand{\sbd}{\sigma_{\mathrm b}}
\newcommand{\hbd}{\widehat\sigma_{\mathrm b}}
\newcommand{\trp}{\mathsf T}
\newcommand{\Id}{\mathrm{Id}}
\newcommand{\dd}{\mathrm d}
\newcommand{\inter}{\operatorname{int}}
\newcommand{\gradS}{\nabla_{\!\Sigma}}
\newcommand{\gradB}{\nabla_{\!\partial\Sigma}}
\DeclareMathOperator{\im}{im}
\DeclareMathOperator{\rank}{rank}
\newcommand{\doiurl}[1]{\href{https://doi.org/#1}{\nolinkurl{doi:#1}}}
\begin{document}

\title[Moving Hypersurfaces with Boundary]{Local Parametrizations and Intrinsic Speeds of \\ Moving Hypersurfaces with Boundary}
\author[D. Bothe]{Dieter Bothe}
\address{Fachbereich Mathematik, Technische Universit\"at Darmstadt,\newline
Peter-Gr\"unberg-Str.~10, D-64287 Darmstadt, Germany}
\email{bothe@mma.tu-darmstadt.de}

\author[M. K\"ohne]{Matthias K\"ohne}
\address{Heinrich-Heine-Uni\-ver\-sit\"at D\"usseldorf,
	Mathematisch-Naturwissenschaftliche Fakult\"at,
	Mathematisches Institut,
	Universit\"atsstr.~1, D-40225 D\"usseldorf, Germany}
\email{matthias.koehne@hhu.de}

\subjclass[2020]{53A07, 58A05, 35R37}
\keywords{Moving hypersurfaces, manifolds with boundary, local parametrizations,
normal speed, co-normal speed, contact lines}

\begin{abstract}
Let a moving hypersurface have a $C^k$ space-time graph, $k\ge1$,
whose boundary is the graph of the moving
boundary. Local parametrizations with time as the first coordinate
and the boundary corresponding to a fixed value of one parameter
exist if and only if the time projection is a submersion on the
graph and on its boundary. Such parametrizations can be chosen with jointly
$C^k$ first spatial derivatives if and only if the unit normal and
the inward unit co-normal are $C^k$. For $k=1$, the normal speed
is $C^1$ on each section if the unit normal is $C^1$, and the
co-normal speed is $C^1$ on the boundary of each section if the
co-normal is $C^1$.
\end{abstract}
\maketitle
\addtolength{\abovedisplayskip}{-1pt}
\addtolength{\belowdisplayskip}{-1pt}

\section{Introduction}\label{sec:introduction}

We study local parametrizations of moving hypersurfaces with boundary
and the regularity of their normal and co-normal speeds.

Our motivation comes from dynamic wetting \cite{Bonn,SA}. When
the interface between two fluids meets a solid wall in $\R^3$, its
boundary on the wall is the contact line. In our joint work with Fricke
\cite[Theorem~3 and Remark~4(ii)]{FKB} we
derived a kinematic equation for the evolution of the contact angle
at a flat wall. Fullana et al.\ \cite[equations~(2.28)--(2.30)]{Fullana}
used this equation to relate the rate of change of the angle to
the contact line speed under a generalized Navier boundary condition.

One form of the kinematic equation, stated as \eqref{eq:kinematic}
in Section~\ref{sec:speeds}, contains the derivative of the
normal speed in the inward co-normal direction, tangent to the
interface and perpendicular to the contact line. We ask which
geometric hypotheses ensure that this derivative exists and is
continuous up to the contact line. We first determine when time can serve as a local parameter while
the boundary is given by a fixed value of another parameter.

Let $J\subset\R$ be an open interval and $n\ge2$. Let $\Sigma$ be
a family of hypersurfaces in $\R^n$ indexed by $t\in J$.
We write $\Sigma(t)$ for the section at time $t$
and $\ds$ for the family of the boundaries $\ds(t)$. We define the
\emph{space-time graph} $\M$ of $\Sigma$ and the \emph{boundary graph}
$\LL$ by
\begin{equation}\label{eq:graphs}
 \M=\bigcup_{t\in J}\{t\}\times\Sigma(t),\qquad
 \LL=\bigcup_{t\in J}\{t\}\times\partial\Sigma(t).
\end{equation}
The time projection $\pi:J\times\R^n\to J$ is given by
$\pi(t,x)=t$. Boundaries and interiors are taken in the manifold
sense. Boundaries may be empty. Section~\ref{sec:fixed} specifies
our conventions for embedded manifolds with boundary.

\begin{assumption}\label{ass:geometry}
For an integer $k\ge1$ we distinguish the following hypotheses.
\begin{enumerate}
\item Each $\Sigma(t)$ is an embedded $C^1$ hypersurface with boundary.
The space-time graph $\M$ is an embedded $C^k$ hypersurface in $J\times\R^n$
with $\partial\M=\LL$.
\item $\pi|_\M:\M\to J$ is a submersion.
\item $\pi|_\LL:\LL\to J$ is a submersion.
\end{enumerate}
\end{assumption}

For $S=\M$ or $S=\LL$, the differential of $\pi|_S$ at $p$ maps
$(a,v)\in T_pS$ to $a$. It is onto $\R$ if and only if $T_pS$
contains a vector of the form $(1,v)$. Thus \textup{(ii)} and
\textup{(iii)} say that every $t\in J$ is a regular value of both
restrictions \cite[Chapter~2, \S1]{GP}. At $p\in\LL$ condition
\textup{(ii)} concerns the full tangent space $T_p\M$, whereas
\textup{(iii)} requires such a vector in $T_p\LL$.
By Proposition~\ref{prop:curves}, the two conditions together hold
if and only if through every point $(t_0,x_0)\in\M$ there passes a
$C^1$ curve $s\mapsto(s,\gamma(s))$ on $\M$ defined on an open interval
about $t_0$. This is the case, for instance, if each $\Sigma(t)$ is the
image of a fixed set under a map which is $C^1$ in time.
Condition \textup{(ii)} is equivalent to the requirement in
\cite[Definition~2.1(i)]{BK} that the spatial part of the unit normal
to $\M$ does not vanish; see Section~\ref{sec:moving}.
A reference to \ass\ includes all three conditions unless we
explicitly specify which parts are assumed.

For a relatively open set $U\subset\M$ put
$U_t=\{x:(t,x)\in U\}$. A spatial unit normal field is a map
$\ns:U\to\R^n$ such that $\ns(t,\cdot)$ is a unit normal field
on $U_t\subset\Sigma(t)$. All statements involving $\ns$ are local.
The sections need not be globally orientable. Thus
$\ns\in C^k(\M;\R^n)$ means that every point of $\M$ has a
neighbourhood $U$ carrying such a $C^k$ field.
For $p=(t,x)\in\LL$, the inward unit co-normal $\Ns(p)$ is the unique
unit vector in $T_x\Sigma(t)$ orthogonal to $T_x\partial\Sigma(t)$
and pointing into $\Sigma(t)$. This defines $\Ns:\LL\to\R^n$
independently of the choice of $\ns$.

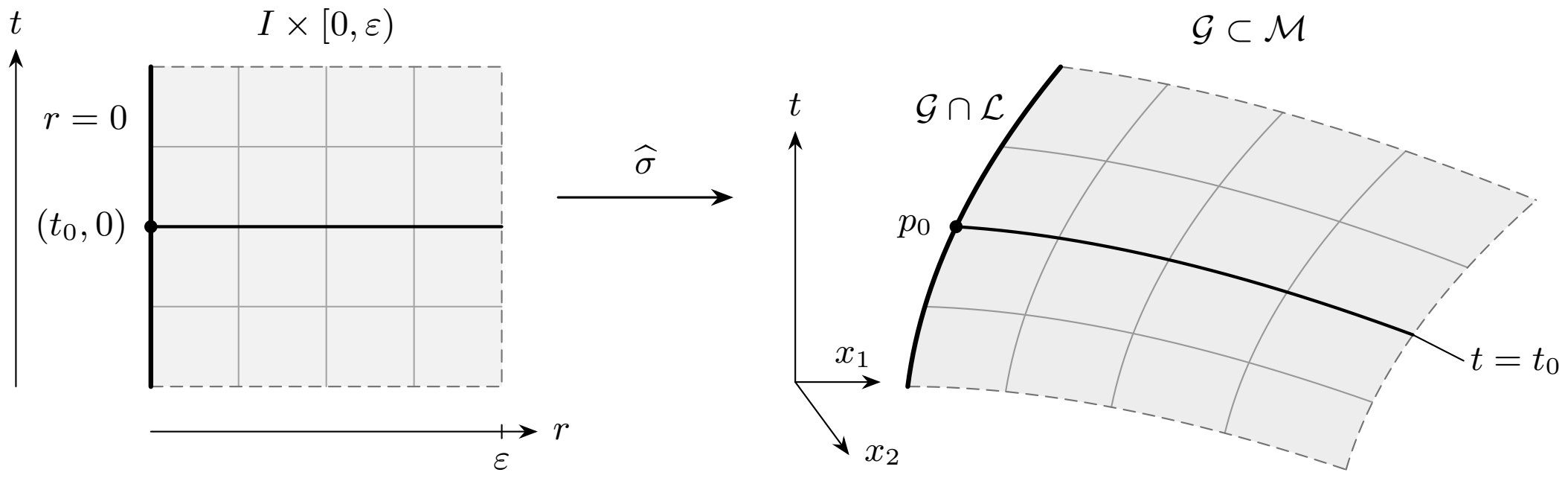
\begin{figure}[!htbp]
\centering
\begin{tikzpicture}[>=Stealth,line cap=round,line join=round,
                    font=\footnotesize,x=1cm,y=1cm]
\begin{scope}
 \fill[black!5] (0,-1.42) rectangle (3.12,1.42);
 \foreach \i in {1,2,3} {
   \draw[black!35,thin] ({.78*\i},-1.42)--({.78*\i},1.42);
 }
 \foreach \a in {-.5,.5}
   \draw[black!35,thin] (0,{1.42*\a})--(3.12,{1.42*\a});
 \draw[black!55,densely dashed] (0,-1.42)--(3.12,-1.42)
                 --(3.12,1.42)--(0,1.42);
 \draw[very thick] (0,-1.42)--(0,1.42);
 \draw[thick] (0,0)--(3.12,0);
 \fill (0,0) circle (1.65pt) node[left=2pt] {$(t_0,0)$};
 \node[left=2pt] at (0,.97) {$r=0$};
 \node[above] at (1.56,1.49) {$I\times[0,\varepsilon)$};
 \draw[->] (0,-1.82)--(3.44,-1.82) node[right] {$r$};
 \draw (3.12,-1.76)--(3.12,-1.88) node[below] {$\varepsilon$};
 \draw[->] (-1.20,-1.42)--(-1.20,1.58) node[above] {$t$};
\end{scope}
\draw[->,semithick] (3.62,.26)--(5.18,.26) node[midway,above=2pt] {$\hs$};
\begin{scope}[shift={(7.16,0)},declare function={
 hgt(\a,\b)=\b*(.35+1.20*\b+.36*\a);
 px(\a,\b)=.68*\a+.25*\a*\a+3.35*\b+.46*hgt(\a,\b);
 py(\a,\b)=1.42*\a-.62*hgt(\a,\b);}]
 \tikzset{slice/.style={domain=0:1,samples=28,variable=\u},
          pathline/.style={domain=-1:1,samples=30,variable=\u}}
 \fill[black!7] plot[slice] ({px(-1,\u)},{py(-1,\u)})
   -- plot[pathline] ({px(\u,1)},{py(\u,1)})
   -- plot[slice,domain=1:0] ({px(1,\u)},{py(1,\u)})
   -- plot[pathline,domain=1:-1] ({px(\u,0)},{py(\u,0)})--cycle;
 \foreach \a in {-.5,.5}
   \draw[black!40,thin] plot[slice] ({px(\a,\u)},{py(\a,\u)});
 \foreach \b in {.25,.5,.75}
   \draw[black!40,thin] plot[pathline] ({px(\u,\b)},{py(\u,\b)});
 \foreach \a in {-1,1}
   \draw[black!55,densely dashed] plot[slice] ({px(\a,\u)},{py(\a,\u)});
 \draw[black!55,densely dashed] plot[pathline] ({px(\u,1)},{py(\u,1)});
 \draw[very thick] plot[pathline] ({px(\u,0)},{py(\u,0)});
 \draw[thick] plot[slice] ({px(0,\u)},{py(0,\u)});
 \fill (0,0) circle (1.65pt) node[left=2pt] {$p_0$};
 \node[left=2pt] at ({px(.74,0)},{py(.74,0)}) {$\GG\cap\LL$};
 \node[above] at (2.61,1.49) {$\GG\subset\M$};
 \draw[thin] ({px(0,1)},{py(0,1)})--++(.45,-.23)
             node[right,inner sep=1.5pt] {$t=t_0$};
 \draw[->] (-1.43,-1.38)--(-1.43,.85) node[above] {$t$};
 \draw[->] (-1.43,-1.38)--(-.67,-1.38) node[pos=.68,above] {$x_1$};
 \draw[->] (-1.43,-1.38)--(-.95,-2.03) node[right] {$x_2$};
\end{scope}
\end{tikzpicture}
\caption{The parametrization \eqref{eq:introchart} for $n=2$, when
there is no $y$-variable. The edge $r=0$ maps to the trajectory of the moving
endpoint (bold curves). The segment $t=t_0$ maps to a portion of
$\{t_0\}\times\Sigma(t_0)$, with $p_0=\hs(t_0,0)$ on $\LL$.
Dashed curves mark the limits of the parameter range.}
\label{fig:timechart}
\end{figure}

Near a point of $\LL$ we seek a local parametrization
$(I\times\DD,\GG,\hs)$ of $\M$ of the form
\begin{equation}\label{eq:introchart}
 \hs(t,\eta)=(t,\sigma(t,\eta)),\qquad
 \eta=(y,r)\in\DD=Y\times[0,\eps),
\end{equation}
where $I\subset J$ is an open interval, $Y\subset\R^{n-2}$ is open
and $\eps>0$. We write $\GG$ for the image of $\hs$ and call
$\sigma$ the \emph{spatial part} of $\hs$. For each $t\in I$ the map
$\sigma(t,\cdot)$ parametrizes a portion of $\Sigma(t)$. We require
that $\hs(I\times Y\times\{0\})=\GG\cap\LL$, so that $r=0$ describes
the boundary for every $t$ (Figure~\ref{fig:timechart}).
At an interior point we take $\DD$
open in $\R^{n-1}$.

Elliott and Fritz \cite[Section~2.1]{EF} assume that a time-dependent
embedding maps a fixed reference manifold onto $\Sigma(t)$ and its
boundary onto $\partial\Sigma(t)$. Composing the embedding at each
$t$ with the same local parametrization of the reference manifold
near its boundary gives $\sigma(t,\cdot)$ in \eqref{eq:introchart}.
Here we construct such parametrizations directly from $\M$ and $\LL$.

A function on $I\times\DD$ is \emph{jointly $C^k$} if all its partial
derivatives in $(t,\eta)$ of total order at most $k$ exist and are
continuous. For $\DD=Y\times[0,\eps)$ we use the extension convention
of Section~\ref{sec:fixed}.

Theorem~\ref{thm:time} shows that, under \ass\textup{(i)}, conditions
\textup{(ii)} and \textup{(iii)} are necessary and sufficient for the
existence of local $C^k$ parametrizations of the form
\eqref{eq:introchart} at every point
of $\M$. Under all three conditions, Theorem~\ref{thm:first} gives
\[
\begin{gathered}
 \ns\in C^k(\M;\R^n),\\
 \Ns\in C^k(\LL;\R^n)
\end{gathered}
\quad\Longleftrightarrow\quad
\begin{gathered}
 \text{at every point one can choose }(I\times\DD,\GG,\hs)\\
 \text{with }\sigma,\ D_\eta\sigma\in C^k(I\times\DD).
\end{gathered}
\]
The proof starts with a single hypersurface. Near a boundary point
we write it in an orthonormal frame as a graph $\mu=\psi(y,\lambda)$
over the region $\lambda\ge\varphi(y)$, as in
\eqref{eq:coordinates}--\eqref{eq:fixedmap} below. The unit normal
determines $D\psi$. Once $D\psi$ is known, the orthogonality of the
inward co-normal to the boundary tangents determines $D\varphi$.
The explicit formulas are given in \eqref{eq:lift}--\eqref{eq:edge} below.
Section~\ref{sec:moving} applies this construction to $\M$ and shows by
examples that neither submersion condition can be omitted.
Theorem~\ref{thm:second} gives the additional conditions on the
derivatives of $\ns$ along $\Sigma(t)$ and of $\Ns$ along
$\partial\Sigma(t)$ for $D_\eta^2\sigma$ to be jointly $C^k$.

For $k=1$, Proposition~\ref{prop:grad} shows that the normal speed
has a continuous surface gradient if $\ns$ is $C^1$, and that the
co-normal speed has a continuous boundary gradient if $\Ns$ is $C^1$.
Suppose that $\partial\Sigma(t)$ lies on a fixed wall $H$, a $C^1$
hypersurface without boundary, and that $\Sigma(t)$ meets $H$
transversely. Then equation~\eqref{eq:contact} below expresses both
speeds in terms of the contact angle and the signed speed of
$\partial\Sigma(t)$ in $H$.

\Needspace{6\baselineskip}
\section{Hypersurfaces with boundary}\label{sec:fixed}

Let $k\ge1$ be an integer. We use the local description of embedded
manifolds with boundary as in \cite{Hirsch,Lee}. A subset
$S\subset\R^n$ is a $d$-dimensional embedded $C^k$ manifold with
boundary if every $p\in S$ admits a local parametrization, a triple
$(\DD,\Gamma,\sigma)$ with the following properties. The domain $\DD$
is a neighbourhood of zero, either open in $\R^d$ or, for $d\ge1$,
relatively open in $\mathbb H^d=\R^{d-1}\times[0,\infty)$. In the latter
case we call $\partial\DD=\DD\cap\{r=0\}$ the \emph{face} of $\DD$,
where $r$ is the last coordinate. For $\DD$ open in $\R^d$ we have
$\partial\DD=\varnothing$ in the manifold sense. The image $\Gamma$
is relatively open in $S$. The map $\sigma:\DD\to\Gamma$ is a
homeomorphism with $\sigma(0)=p$ and, as a map into $\R^n$, is
$C^k$ with $\rank D\sigma=d$ throughout $\DD$. At the face, $C^k$
means locally the restriction of a $C^k$ map on an open set of $\R^d$.
Derivatives there are independent of the extension by continuity.
A hypersurface has $d=n-1$. We put $\R^0=\{0\}$ and interpret empty
sums as zero. For $d=0$ the only parameter domain is $\R^0$.
The same conventions apply to subsets of $\R\times\R^n$, in
particular to $\M$ and $\LL$, with ambient dimension $n+1$.

A point $p$ is interior if it has a parametrization with domain open
in $\R^d$. For $d\ge1$, we define $\partial S$ to consist of points
admitting a parametrization with domain relatively open in $\mathbb H^d$.
These cases are mutually exclusive. Indeed, let $P:\R^n\to\R^d$ be
linear with $P D\sigma(0)$ invertible.
For a local extension $\widetilde\sigma$ there is an open
neighbourhood $\mathcal B$ of zero on which $P\circ\widetilde\sigma$ is a
$C^k$ diffeomorphism onto its image. Since $\Gamma$ is relatively
open and $\sigma^{-1}$ continuous, we have
\begin{equation}\label{eq:inv}
 \sigma^{-1}
 =\big(\big((P\circ\widetilde\sigma)|_{\mathcal B}\big)^{-1}\circ P\big)|_S
 \qquad\text{locally near }p .
\end{equation}
Thus changes of parameters and their inverses are $C^k$. If $p$
admitted both types of parametrization, the last component of the
change from the open subset of $\R^d$ to the subset of $\mathbb H^d$
would attain its minimum at zero. Its differential would vanish,
contradicting invertibility of the derivative of the change of
parameters. Consequently, we have
$\sigma(\partial \DD)=\Gamma\cap\partial S$ for every local
parametrization $(\DD,\Gamma,\sigma)$. Indeed, for $\eta_0\in\DD$ the
map $\eta\mapsto\sigma(\eta_0+\eta)$ restricts to a local
parametrization at $\sigma(\eta_0)$ whose domain is relatively open
in $\mathbb H^d$ if $\eta_0\in\partial\DD$, and open in $\R^d$
otherwise.

For $0\le\ell\le k$, a scalar-, vector- or matrix-valued field $f$
on $S$ is $C^\ell$ if $f\circ\sigma$ is $C^\ell$ componentwise in
local parametrizations covering $S$, equivalently in every such
parametrization. By \eqref{eq:inv}, a $C^\ell$ map with values in an
embedded $C^k$ manifold is $C^\ell$ in its local coordinates.
The given $C^k$ manifold $S$ may have additional regularity.
For an integer $m\ge1$, possibly larger than $k$, we say that $S$ is
of class $C^m$ \emph{up to the boundary} if every
point of $S$, including every boundary point, admits a local
parametrization of class $C^m$, that is, if $S$ is also an
embedded $C^m$ manifold with boundary in the above sense.

We define $T_p S=\im D\sigma(0)$. Near $p\in\partial S$ we may take
$\DD=Y\times[0,\eps)$ with $Y\subset\R^{d-1}$ open and write
$\eta=(y,r)$. The subscript $\mathrm b$ denotes restriction to the
face $r=0$, identified with $Y$. Thus $\sbd(y)=\sigma(y,0)$ for
$y\in Y$, and $(Y,\Gamma\cap\partial S,\sbd)$ parametrizes
$\partial S$ at $p$. We define the boundary tangent space and
the closed tangent half-space by
\[
 T_p\partial S=\im D\sbd(0),\qquad
 T_p^+S=D\sigma(0)\mathbb H^d .
\]

Let $(\DD',\Gamma',\sigma')$ be a second local parametrization at $p$
and $\chi=\sigma^{-1}\circ\sigma'$ the change of parameters on
$\{\eta'\in \DD':\sigma'(\eta')\in\Gamma\}$. The last component of
$\chi$ vanishes on the face and is nonnegative on its domain. Hence
\[
 D\chi(0)=\begin{pmatrix}A&\ast\\0&\beta\end{pmatrix},
 \qquad \beta=\partial_r\chi_d(0)>0.
\]
The inequality follows because the right derivative of $\chi_d$
in $r$ is nonnegative and $D\chi(0)$ is invertible. Thus
$D\chi(0)\mathbb H^d=\mathbb H^d$, so $T_p^+S$ is independent of the
parametrization. A vector belongs to $T_p^+S$ if and only if it is
the right derivative at zero of a $C^1$ curve $[0,\delta)\to S$
starting at $p$. Indeed, let $\gamma:[0,\delta)\to S$ be such a
curve. By \eqref{eq:inv}, $\xi=\sigma^{-1}\circ\gamma$ is a $C^1$ curve
in $\DD\subset\mathbb H^d$ near $s=0$, with $\xi(0)=0$ and
$\gamma=\sigma\circ\xi$. Since $\xi_d(s)\ge0=\xi_d(0)$, the right
derivatives at zero satisfy
\[
 \xi_d'(0)\ge0,\qquad
 \gamma'(0)=D\sigma(0)\xi'(0)\in D\sigma(0)\mathbb H^d=T_p^+S .
\]
Conversely, for
$\xi\in\mathbb H^d$ the curve $s\mapsto\sigma(s\xi)$ has right
derivative $D\sigma(0)\xi$ at zero. We call the vectors
in $T_p^+S\setminus T_p\partial S$ inward.
Let $P_{T_p\partial S}$ denote the orthogonal projection of $\R^n$
onto $T_p\partial S$. Then
\[
  (\Id-P_{T_p\partial S})\partial_r\sigma'(0)
    =\beta(\Id-P_{T_p\partial S})\partial_r\sigma(0).
\]
Consequently the inward unit co-normal of $\partial S$ in $S$ is
well defined by
\begin{equation}\label{eq:conormal}
 N_{\partial S}(p)
   =\frac{(\Id-P_{T_p\partial S})\partial_r\sigma(0)}
          {|(\Id-P_{T_p\partial S})\partial_r\sigma(0)|}.
\end{equation}
It is the unique unit vector in $T_p^+S$ orthogonal to $T_p\partial S$.
The full rank of $D\sigma(0)$ ensures that the denominator is nonzero.
The formula at nearby boundary points also gives
$N_{\partial S}\in C^{k-1}(\partial S;\R^n)$.

\Needspace{11\baselineskip}
\begin{lemma}\label{lem:projection}
Let $S\subset\R^{d+1}$ be a $C^k$ hypersurface with $0\in\partial S$,
where $d\ge1$. In coordinates $(z,\lambda,\mu)\in\R^{d-1}\times\R^2$
define the projections
\[
 P(z,\lambda,\mu)=(z,\lambda),\qquad P_0(z,\lambda,\mu)=z .
\]
Suppose that
\begin{equation}\label{eq:projrank}
 P|_{T_0S}:T_0S\to\R^d,\qquad
 P_0|_{T_0\partial S}:T_0\partial S\to\R^{d-1}
\end{equation}
are isomorphisms and that $v=(P|_{T_0S})^{-1}(0,1)$ is inward.
Then there are an open neighbourhood $Z$ of zero in $\R^{d-1}$, open
intervals $K_\lambda,K_\mu$ about zero and functions
$\psi\in C^k(Z\times K_\lambda;K_\mu)$ and
$\varphi\in C^k(Z;K_\lambda)$ such that in
$U=Z\times K_\lambda\times K_\mu$,
\begin{equation}\label{eq:pair}
\begin{aligned}
 S\cap U&=\{(z,\lambda,\mu)\in U:
         \mu=\psi(z,\lambda),\ \lambda\ge\varphi(z)\},\\
 \partial S\cap U&=\{(z,\lambda,\mu)\in U:
         \mu=\psi(z,\lambda),\ \lambda=\varphi(z)\}.
\end{aligned}
\end{equation}
\end{lemma}

\begin{proof}
Let $(\DD,\Gamma,\rho)$ parametrize $S$ at the origin and
$\widetilde\rho$ be a $C^k$ extension to an open neighbourhood
$\mathcal B$ of zero with $\mathcal B\cap\mathbb H^d\subset\DD$.
By \eqref{eq:projrank} we may choose $\mathcal B$ so that
$P\circ\widetilde\rho$ is a diffeomorphism from $\mathcal B$ onto
an open set $V\subset\R^d$. For its inverse $\Theta:V\to\mathcal B$
we have
\[
 (\widetilde\rho\circ\Theta)(z,\lambda)=(z,\lambda,\psi(z,\lambda)).
\]
For $(z,\lambda)\in V$, the point $\Theta(z,\lambda)$ belongs to
$\mathbb H^d$ if and only if $\Theta_d(z,\lambda)\ge0$, and to
$\partial\mathbb H^d$ if and only if $\Theta_d(z,\lambda)=0$.
Differentiating $P\circ\widetilde\rho\circ\Theta=\Id$ gives
$D\rho(0)\partial_\lambda\Theta(0,0)=v$. Since $v$ is inward,
$\partial_\lambda\Theta_d(0,0)>0$ by the definition of $T_0^+S$.

The implicit function theorem gives a $C^k$ function $\varphi$ near
zero with $\varphi(0)=0$ and $\Theta_d(z,\varphi(z))=0$. There is an
open neighbourhood $V_0\subset V$ of $(0,0)$ on which
$\partial_\lambda\Theta_d>0$. Since $\rho(\mathcal B\cap\mathbb H^d)$
is relatively open in $S$, some open neighbourhood $U_0$ of zero
in $\R^{d+1}$ satisfies $S\cap U_0=\rho(\mathcal B\cap\mathbb H^d)$.
We choose $Z,K_\lambda,K_\mu$ so that
\[
 Z\times K_\lambda\times K_\mu\subset U_0,\quad
 Z\times K_\lambda\subset V_0,\quad
 \psi(Z\times K_\lambda)\subset K_\mu,\quad
 \varphi(Z)\subset K_\lambda .
\]
This is possible by continuity at zero, first fixing a sufficiently
small $K_\mu$, then $K_\lambda$ and finally $Z$. For each $z\in Z$,
$\Theta_d(z,\cdot)$ is strictly increasing on $K_\lambda$ and vanishes
at $\varphi(z)$. Thus $\Theta_d(z,\lambda)\ge0$ if and only if
$\lambda\ge\varphi(z)$. This proves both equalities in \eqref{eq:pair}.
\end{proof}

Under the isomorphism assumptions \eqref{eq:projrank}, the nonzero
vector $v$ cannot lie in $T_0\partial S$ since \mbox{$P_0v=0$}. Hence either
$v$ or $-v$ is inward. In the second case replacing $\lambda$ by
$-\lambda$ ensures that the hypothesis of the lemma holds.

For a graph over a tangent plane the normal determines the derivative
of the height function, as in Pr\"uss and Simonett
\cite[Section~2.8]{PS}. At a boundary point one must also describe
the domain of the graph. We use the inward co-normal to determine
the derivative of the function defining its boundary.

Let $S\subset\R^n$ be a $C^k$ hypersurface, $x_0\in\partial S$
and $n_S$ a continuous local unit normal field. We choose an orthonormal
basis $\tau_1,\ldots,\tau_{n-2}$ of $T_{x_0}\partial S$ and put
\[
 N_0=N_{\partial S}(x_0),\qquad \nu_0=n_S(x_0).
\]
The orthonormal frame $(\tau_1,\ldots,\tau_{n-2},N_0,\nu_0)$
defines coordinates $(y,\lambda,\mu)$ by
\begin{equation}\label{eq:coordinates}
 x=x_0+\sum_{j=1}^{n-2}y_j\tau_j+\lambda N_0+\mu\nu_0 .
\end{equation}
In these coordinates the restrictions of $P$ and $P_0$
in Lemma~\ref{lem:projection} to $T_{x_0}S$ and $T_{x_0}\partial S$
are isometries onto $\R^{n-1}$ and $\R^{n-2}$, respectively.
Since $P N_0=(0,1)$, the lemma applies with $d=n-1$ and $z=y$.
At the centre we have
\begin{equation}\label{eq:center}
 \varphi(0)=0,\quad D\varphi(0)=0,\qquad
 \psi(0,0)=0,\quad D\psi(0,0)=0 .
\end{equation}
Indeed, the graph has tangent space $\{\mu=0\}$ at the origin,
so $D\psi(0,0)=0$. Its boundary projects onto the graph of $\varphi$
with tangent space $\{\lambda=0\}$ in the $(y,\lambda)$ coordinates.

With $r=\lambda-\varphi(y)$ we choose an open neighbourhood
$Y\subset Z$ of zero and $\eps>0$ such that $\varphi(y)+r\in K_\lambda$
for all $(y,r)\in \DD=Y\times[0,\eps)$. By \eqref{eq:pair} a local
parametrization of $S$ at $x_0$ is $(\DD,\Gamma,\sigma)$ with
$\Gamma=\sigma(\DD)$ and
\begin{equation}\label{eq:fixedmap}
 \begin{aligned}
 \sigma(y,r)&=x_0+\sum_{j=1}^{n-2}y_j\tau_j+
                   (\varphi(y)+r)N_0+u(y,r)\nu_0,\\
 u(y,r)&=\psi(y,\varphi(y)+r).
 \end{aligned}
\end{equation}
In particular, $\partial_{y_j}\sigma(0,0)=\tau_j$ and
$\partial_r\sigma(0,0)=N_0$. At the other points of the face,
$\partial_r\sigma(y,0)$ is still inward, because $\rank D\sigma=n-1$,
but in general it is not orthogonal to $\partial S$. It is the sum of
a positive multiple of $N_{\partial S}(\sigma(y,0))$ and a vector
tangent to $\partial S$, which need not vanish.

To determine $D\sigma$, we use the unit normal on $\Gamma$ and the
inward unit co-normal on $\Gamma\cap\partial S$. We define
$q:\DD\to\R^n$ and $c:Y\to\R^n$ by
\[
 q(y,r)=n_S(\sigma(y,r)),\qquad
 c(y)=N_{\partial S}(\sbd(y))=N_{\partial S}(\sigma(y,0)).
\]
For $\DD$ sufficiently small, $q\cdot\nu_0>0$ on $\DD$.
For $e\in\nu_0^\perp$ define
$L_e:\DD\to\R^n$ by
\begin{equation}\label{eq:lift}
 L_e(\eta)=e-\frac{q(\eta)\cdot e}{q(\eta)\cdot\nu_0}\,\nu_0.
\end{equation}
For $b\in\R^{n-1}$ put $e=\sum_{j=1}^{n-2}b_j\tau_j+b_{n-1}N_0$.
Then $D\psi(y,\varphi(y)+r)b=L_e(y,r)\cdot\nu_0$. Indeed, $L_e$ is the unique tangent field
along $\sigma$ with orthogonal projection $e$ onto $\nu_0^\perp$.
Differentiating \eqref{eq:fixedmap} gives
\begin{equation}\label{eq:columns}
 \begin{aligned}
  \partial_r\sigma(y,r)&=L_{N_0}(y,r),\\
  \partial_{y_j}\sigma(y,r)&=L_{\tau_j}(y,r)
                     +\partial_{y_j}\varphi(y)L_{N_0}(y,r).
 \end{aligned}
\end{equation}
At $r=0$ the vector $\partial_{y_j}\sigma(y,0)$ is orthogonal to
$c(y)$. Consequently
\begin{equation}\label{eq:edge}
 \partial_{y_j}\varphi(y)=
 -\frac{c(y)\cdot L_{\tau_j}(y,0)}
       {c(y)\cdot L_{N_0}(y,0)},\qquad 1\le j\le n-2 .
\end{equation}
In fact $c(y)\cdot L_{N_0}(y,0)$ is the length of the nonzero
projection in the numerator of \eqref{eq:conormal}, so it is positive.
Since $\partial_{y_j}\varphi$ is independent of $r$, substitution
of \eqref{eq:edge} into the second line of \eqref{eq:columns} determines
$\partial_{y_j}\sigma$ for every $0\le r<\eps$. For $n=2$ there is
no $y$-variable and $D\sigma$ is given by $\partial_r\sigma=L_{N_0}$.

At an interior point $x_0\in S\setminus\partial S$ no boundary
function is needed. Let $\nu_0=n_S(x_0)$ and choose an orthonormal
basis $\tau_1,\ldots,\tau_{n-1}$ of $T_{x_0}S$. The restriction to $S$
of the orthogonal projection of $\R^n$ onto $x_0+T_{x_0}S$ has
invertible differential at $x_0$. As in the first step of the proof of
Lemma~\ref{lem:projection}, its local inverse is a local $C^k$
parametrization $(\DD,\Gamma,\sigma)$ of $S$ at $x_0$, with $\DD$ open
in $\R^{n-1}$ and
\begin{equation}\label{eq:fixedinterior}
 \sigma(\eta)=x_0+\sum_{j=1}^{n-1}\eta_j\tau_j+\psi(\eta)\nu_0,
 \qquad \psi(0)=0,\quad D\psi(0)=0 .
\end{equation}
For $\DD$ sufficiently small, $q=n_S\circ\sigma$ satisfies
$q\cdot\nu_0>0$ on $\DD$. With $L_e$ as in \eqref{eq:lift} we then have
\begin{equation}\label{eq:interiorcolumns}
 \partial_{\eta_j}\sigma=L_{\tau_j},\qquad 1\le j\le n-1 .
\end{equation}

To prove regularity up to $r=0$ we extend the functions to negative
$r$ by the finite reflection formula of Hestenes \cite{Hestenes}.
Part~\textup{(ii)} of the next lemma keeps track of derivatives in
$\eta$ when the function also depends on $t$. For extensions of
class $C^\infty$ see Seeley \cite{Seeley}.
\pagebreak

\begin{lemma}\label{lem:extension}
Let $d,m\ge1$ be integers, $Y\subset\R^{d-1}$ open, $\eps>0$ and
$\eta=(y,r)$. Set
\[
 \DD_+=Y\times[0,\eps),\qquad
 \DD_m=Y\times(-\eps/(m+1),\eps).
\]
Let $a_1,\ldots,a_{m+1}\in\R$ be the unique solution of the system
\[
   \sum_{i=1}^{m+1}a_i(-i)^\ell=1,\qquad 0\le\ell\le m .
\]
For $f:\DD_+\to\R$ define $\widetilde f:\DD_m\to\R$ by
\begin{equation}\label{eq:extend}
 \widetilde f(y,r)=
 \begin{cases}
  f(y,r), & r\ge0,\\[1mm]
  \displaystyle\sum_{i=1}^{m+1}a_i f(y,-ir), & r<0 .
 \end{cases}
\end{equation}
\begin{enumerate}
\item If $f$ is continuous and $C^m$ in the interior, with all
derivatives up to order $m$ extending continuously to $r=0$,
then $\widetilde f\in C^m(\DD_m)$.
\item Let $I$ be an open interval, $k\ge1$, $s\ge0$ integers and
$m=k+s$. If $f:I\times\DD_+\to\R$ satisfies
$D_\eta^\ell f\in C^k(I\times\DD_+)$ for $0\le\ell\le s$, then \eqref{eq:extend}
applied at each $t\in I$ gives
$D_\eta^\ell\widetilde f\in C^k(I\times\DD_m)$ for $0\le\ell\le s$.
Here $D_\eta^0 f=f$.
\end{enumerate}
Both assertions hold componentwise.
\end{lemma}

\begin{proof}
The system for the $a_i$ has a Vandermonde matrix with distinct
nodes $-1,\ldots,-(m+1)$ and hence a unique solution. For
$-\eps/(m+1)<r<0$ all the arguments $-ir$ lie in $(0,\eps)$.
If $\alpha$ is a multi-index with $|\alpha|\le m$ and
$\alpha_d=\ell$, the derivative $\partial^\alpha\widetilde f$ for
$r<0$ is a sum of derivatives of $f$ with coefficients $a_i(-i)^\ell$.
Since these sum to one, the limits from $r<0$ and $r>0$ coincide
at $r=0$.

Let $G_\alpha$ be the continuous extension of
$\partial^\alpha\widetilde f$ from $\DD_m\cap\{r\ne0\}$ to $\DD_m$.
For $|\alpha|<m$, $1\le j\le d$ and each coordinate segment from
$\eta$ to $\eta+h e_j$ in $\DD_m$ we have
\[
 G_\alpha(\eta+h e_j)-G_\alpha(\eta)
   =\int_0^h G_{\alpha+e_j}(\eta+\xi e_j)\,\dd\xi .
\]
For segments disjoint from $\{r=0\}$ this is the fundamental theorem
of calculus. A segment crossing $\{r=0\}$ splits into two segments
ending there, on which the identity holds by continuity. For a segment
in $\{r=0\}$ we translate it
by a small positive amount in $r$ and pass to the limit using uniform
continuity on a compact neighbourhood. Dividing by $h$ and letting
$h\to0$ yields $\partial_{\eta_j}G_\alpha=G_{\alpha+e_j}$.
Induction starting from $G_0=\widetilde f$ proves \textup{(i)}.

For \textup{(ii)}, fix $t\in I$. The derivatives of $f(t,\cdot)$
in $\eta$ up to order $s$ are $C^k$, so \textup{(i)} gives a
$C^{k+s}$ extension in $\eta$. For a multi-index $\alpha$ with
$|\alpha|\le s$ and for $r<0$ we have
\[
 \partial_\eta^\alpha\widetilde f(t,y,r)
   =\sum_{i=1}^{m+1}a_i(-i)^{\alpha_d}
        (\partial_\eta^\alpha f)(t,y,-ir).
\]
A further derivative of total order at most $k$, including $\ell$
differentiations in $r$, has the same trace on both sides because
$\sum_i a_i(-i)^{\alpha_d+\ell}=1$ for $\alpha_d+\ell\le m$.
Applying the segment argument also in $t$ proves joint $C^k$
regularity.
\end{proof}

\begin{proposition}\label{prop:static}
Let $S\subset\R^n$ be an embedded $C^k$ hypersurface with boundary.
Then $S$ is of class $C^{k+1}$ up to the boundary if and only if
\[
       n_S\in C^k(S;\R^n),\qquad
       N_{\partial S}\in C^k(\partial S;\R^n).
\]
Here $n_S$ denotes any continuous local unit normal, and both
regularity conditions refer to the given $C^k$ structure.
\end{proposition}

\begin{proof}
Suppose both fields are of class $C^k$. Near $x_0\in\partial S$,
the maps $q$ and $c$ in \eqref{eq:lift}--\eqref{eq:edge} are $C^k$.
Consequently $L_e$, $D\varphi$ and finally $D\sigma$ are $C^k$.
Thus $\sigma\in C^{k+1}(\DD;\R^n)$. Indeed, all derivatives up to
order $k+1$ in the interior extend continuously to $r=0$, so
Lemma~\ref{lem:extension}\textup{(i)} applies with $m=k+1$.

At an interior point $x_0$ we use the parametrization
\eqref{eq:fixedinterior}. Since $q=n_S\circ\sigma$ is $C^k$, so are
the fields $L_{\tau_j}$. By \eqref{eq:interiorcolumns},
$D\sigma\in C^k$ and $\sigma\in C^{k+1}$.

Conversely, let $(\DD',\Gamma',\rho)$ be a $C^{k+1}$ local
parametrization at $x_0$. With $E=D\rho$ the orthogonal projection
onto the tangent space along $\rho$ is
\begin{equation}\label{eq:proj}
              P_E=E(E^\trp E)^{-1}E^\trp .
\end{equation}
Since $E$ has full column rank, $P_E$ is $C^k$.
For $\nu_0=n_S(x_0)$ the vector $(\Id-P_E)\nu_0$ equals $\nu_0$
at zero. Near zero its normalization agrees with $n_S\circ\rho$,
since both have positive scalar product with $\nu_0$.
If $x_0\in\partial S$, put $\rho_{\mathrm b}(y)=\rho(y,0)$.
For $n>2$, \eqref{eq:proj} applied to $D\rho_{\mathrm b}$ gives
the projection in \eqref{eq:conormal}. For $n=2$ this projection is zero.
Hence both fields are $C^k$ in these parameters and therefore also
in the original $C^k$ parametrizations.
\end{proof}

\begin{example}\label{ex:static}
The second condition in Proposition~\ref{prop:static} cannot be
omitted. For the $C^k$ hypersurface
\[
 S=\{(y,\lambda,0)\in\R^3:\lambda\ge |y|^{k+1/2}\}
\]
the unit normal is constant. If $\partial S$ were $C^{k+1}$ near
zero, projection onto its tangent line would have a $C^{k+1}$ local
inverse. Yet its second component $y\mapsto |y|^{k+1/2}$ is not
$C^{k+1}$ at zero.
\end{example}

\section{Moving hypersurfaces}\label{sec:moving}

A local parametrization of $\M$ need not have time as one of
its parameters. Under \ass\textup{(i)} we determine when the first
parameter can be chosen to be time, with the face of the parameter
domain mapping onto the corresponding part of $\LL$.
For the geometry of parametrized hypersurfaces and their motion
in the absence of a boundary see Pr\"uss and Simonett
\cite[Sections~2.1, 2.2 and~2.5]{PSbook}.

We use local $C^k$ parametrizations $(I\times\DD,\GG,\hs)$ of $\M$
at $p=(t_0,x_0)$ as in Section~\ref{sec:fixed}, now centred at $(t_0,0)$.
Here $I\subset J$ is an open interval about $t_0$ and
\begin{equation}\label{eq:timechart}
 \begin{aligned}
 \sigma &: I\times\DD\to\R^n,\qquad \sigma(t_0,0)=x_0,\\
 \hs &: I\times\DD\to\GG,\qquad \hs(t,\eta)=(t,\sigma(t,\eta)).
 \end{aligned}
\end{equation}
By definition, $\hs$ is a homeomorphism onto a relatively open
subset $\GG$ of $\M$, and $\rank D\hs=n$. For $p\in\inter\M$
the set $\DD$ is open in $\R^{n-1}$.
For $p\in\LL$ we take $\DD=Y\times[0,\eps)$, $Y$ open in $\R^{n-2}$, with
\[
    \hs(I\times Y\times\{0\})=\GG\cap\LL .
\]
For $t\in I$ put $\Gamma_t=\{x:(t,x)\in\GG\}$. Since $\hs$ preserves
time, it restricts to a homeomorphism from $\{t\}\times\DD$ onto
$\{t\}\times\Gamma_t$. The last $n-1$ columns of $D\hs$ are independent
and have zero time component, so $\rank D_\eta\sigma=n-1$. Thus
$(\DD,\Gamma_t,\sigma(t,\cdot))$ is a local parametrization of
$\Sigma(t)$ at $\sigma(t,0)$.

For $p\in\LL$ the restriction to $r=0$ leaves $t$ and $y$ as
parameters. With $\sbd(t,y)=\sigma(t,y,0)$ and
$\hbd(t,y)=\hs(t,y,0)=(t,\sbd(t,y))$, the triple $(I\times Y,\GG\cap\LL,\hbd)$
parametrizes $\LL$ at $p$. For each $t\in I$,
$(Y,\Gamma_t\cap\partial\Sigma(t),\sbd(t,\cdot))$ parametrizes
$\partial\Sigma(t)$ at $\sbd(t,0)$.

\begin{theorem}\label{thm:time}
Under \ass\textup{(i)}, local $C^k$ parametrizations of the form
\eqref{eq:timechart} exist at every point if and only if
\ass\textup{(ii)} and \textup{(iii)} hold. More precisely, at a
given $p=(t_0,x_0)$ the necessary and sufficient conditions are
\begin{equation}\label{eq:rank}
 \dd(\pi|_\M)_p\ne0,\qquad
 \dd(\pi|_\LL)_p\ne0\quad\text{if }p\in\LL .
\end{equation}
If $p\in\LL$, the spatial part $\sigma$ of $\hs$ may be chosen in the form
\begin{equation}\label{eq:movingmap}
 \begin{aligned}
 \sigma(t,y,r)&=x_0+\sum_{j=1}^{n-2}y_j\tau_j+
          (\varphi(t,y)+r)N_0+u(t,y,r)\nu_0,\\
 u(t,y,r)&=\psi(t,y,\varphi(t,y)+r),
 \end{aligned}
\end{equation}
where the frame is that of \eqref{eq:coordinates} for $\Sigma(t_0)$
at $x_0$, kept fixed for $t\in I$. The functions $\varphi$ and $\psi$
are jointly $C^k$ on open neighbourhoods of $(t_0,0)$ and $(t_0,0,0)$,
respectively, and satisfy \eqref{eq:center} in the spatial
variables at $t=t_0$.
If $p\in\inter\M$, the spatial part may be chosen in the form
\begin{equation}\label{eq:interior}
 \sigma(t,\eta)=x_0+\sum_{j=1}^{n-1}\eta_j\tau_j+\psi(t,\eta)\nu_0,
 \qquad \psi(t_0,0)=0,\quad D_\eta\psi(t_0,0)=0,
\end{equation}
where the frame is that of \eqref{eq:fixedinterior} for $\Sigma(t_0)$
at $x_0$, kept fixed for $t\in I$, and $\psi$ is jointly $C^k$ on
$I\times\DD$. Under \ass\ each section is of class $C^k$ up to the boundary.
\end{theorem}

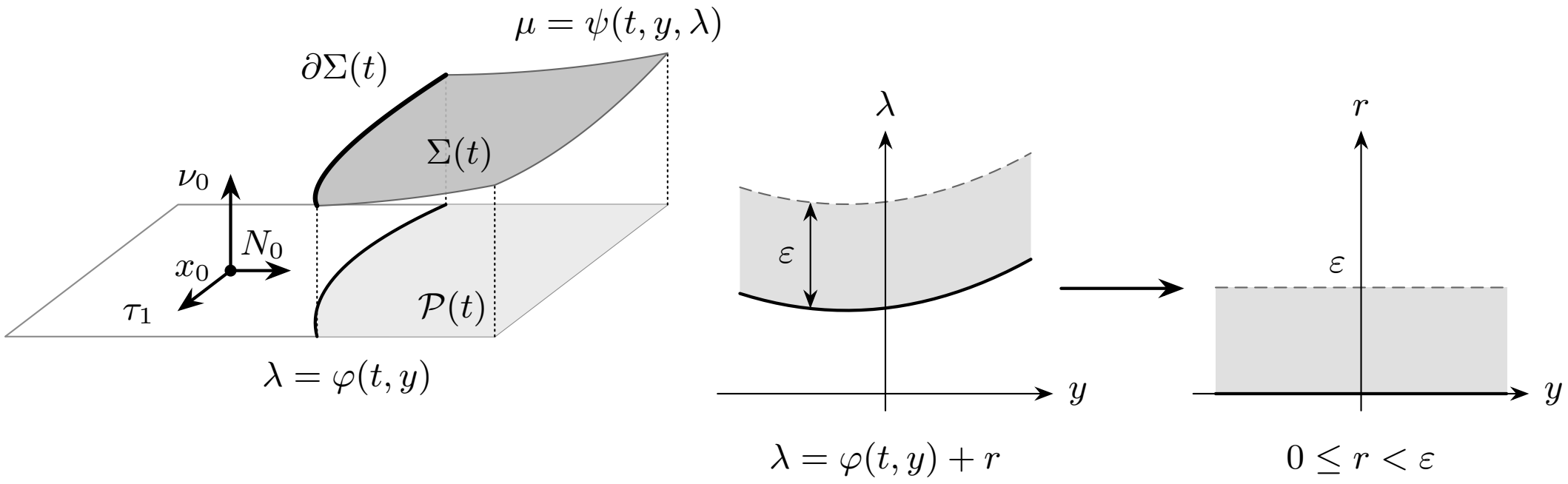
\begin{figure}[tbp]
\centering
\begin{tikzpicture}[>=Stealth,line cap=round,line join=round,
   declare function={ph(\x)=0.91+0.14*\x+0.20*\x*\x; band(\x)=ph(\x)+1.13;}]
\begin{scope}[scale=1.08,x={(1cm,0cm)},y={(-0.55cm,-0.42cm)},z={(0cm,1cm)},
   declare function={
     ps(\x,\y)=0.92+0.03*\y+0.05*(\y-1.3)*(\y-1.3)+0.07*\x*\x;
   }]
  \draw[black!45] (-1.15,-1.3,0) -- (2.9,-1.3,0) -- (2.9,1.3,0) -- (-1.15,1.3,0) -- cycle;
  \fill[black!8] plot[domain=-1.3:1.3,samples=30,variable=\s] ({ph(\s)},{\s},{0})
       -- (2.9,1.3,0) -- (2.9,-1.3,0) -- cycle;
  \draw[thick] plot[domain=-1.3:1.3,samples=30,variable=\s] ({ph(\s)},{\s},{0});
  \foreach \yy in {-1.3,1.3}
    \draw[densely dotted] ({ph(\yy)},{\yy},{0}) -- ({ph(\yy)},{\yy},{ps(\yy,ph(\yy))});
  \draw[densely dotted] (2.9,1.3,0) -- (2.9,1.3,{ps(1.3,2.9)});
  \draw[densely dotted] (2.9,-1.3,0) -- (2.9,-1.3,{ps(-1.3,2.9)});
  \draw[->,thick] (0,0,0) -- (0.5,0,0);
  \draw[->,thick] (0,0,0) -- (0,0.8,0);
  \draw[->,thick] (0,0,0) -- (0,0,0.8);
  \fill (0,0,0) circle (1.4pt);
  \node[above=2.3pt,inner sep=0.65pt,fill=white,font=\footnotesize] at (0.265,0,0) {$N_0$};
  \node[left=1pt,font=\footnotesize] at (0,0.85,0) {$\tau_1$};
  \node[left=1pt,font=\footnotesize] at (0,0,0.75) {$\nu_0$};
  \node[left=1pt,font=\footnotesize] at (0,0,0) {$x_0$};
  \fill[black!25,opacity=0.9]
       plot[domain=-1.3:1.3,samples=30,variable=\s] ({ph(\s)},{\s},{ps(\s,ph(\s))})
       -- plot[domain={ph(1.3)}:2.9,samples=20,variable=\s] ({\s},{1.3},{ps(1.3,\s)})
       -- plot[domain=1.3:-1.3,samples=30,variable=\s] ({2.9},{\s},{ps(\s,2.9)})
       -- plot[domain=2.9:{ph(-1.3)},samples=20,variable=\s] ({\s},{-1.3},{ps(-1.3,\s)}) -- cycle;
  \draw[black!60]
       plot[domain={ph(1.3)}:2.9,samples=20,variable=\s] ({\s},{1.3},{ps(1.3,\s)})
       -- plot[domain=1.3:-1.3,samples=30,variable=\s] ({2.9},{\s},{ps(\s,2.9)})
       -- plot[domain=2.9:{ph(-1.3)},samples=20,variable=\s] ({\s},{-1.3},{ps(-1.3,\s)});
  \draw[very thick] plot[domain=-1.3:1.3,samples=30,variable=\s] ({ph(\s)},{\s},{ps(\s,ph(\s))});
  \node[font=\footnotesize] at (1.95,0.1,{ps(0.1,1.95)}) {$\Sigma(t)$};
  \node[above left=0pt,font=\footnotesize] at ({ph(-0.9)},{-0.9},{ps(-0.9,ph(-0.9))}) {$\partial\Sigma(t)$};
  \node[font=\footnotesize] at (2.25,0.75,0) {$\mathcal P(t)$};
  \node[below=2pt,font=\footnotesize] at ({ph(1.3)+0.25},{1.3},{0}) {$\lambda=\varphi(t,y)$};
  \node[above=1pt,font=\footnotesize] at (2.5,-1.3,{ps(-1.3,2.5)}) {$\mu=\psi(t,y,\lambda)$};
\end{scope}
\begin{scope}[shift={(5.85,-1.1)},font=\footnotesize,y=0.84cm]
 \fill[black!12] plot[domain=-1.3:1.3,samples=40,variable=\s]
   ({\s},{ph(\s)}) -- plot[domain=1.3:-1.3,samples=40,variable=\s]
   ({\s},{band(\s)}) -- cycle;
 \draw[thick] plot[domain=-1.3:1.3,variable=\s] ({\s},{ph(\s)});
 \draw[densely dashed,black!60] plot[domain=-1.3:1.3,variable=\s]
   ({\s},{band(\s)});
 \draw[->] (-1.50,0)--(1.5,0) node[right] {$y$};
 \draw[->] (0,-.18)--(0,2.80) node[above] {$\lambda$};
 \draw[<->] (-.67,{ph(-.67)})--(-.67,{band(-.67)}) node[midway,left] {$\eps$};
 \node at (0,-.70) {$\lambda=\varphi(t,y)+r$};
 \begin{scope}[shift={(4.25,0)}]
  \fill[black!12] (-1.3,0) rectangle (1.3,1.13);
  \draw[densely dashed,black!60] (-1.3,1.13)--(1.3,1.13);
  \draw[->] (-1.50,0)--(1.5,0) node[right] {$y$};
  \draw[->] (0,-.18)--(0,2.80) node[above] {$r$};
  \draw[thick] (-1.3,0)--(1.3,0);
  \node[above left] at (0,1.13) {$\eps$};
  \node at (0,-.70) {$0\le r<\eps$};
 \end{scope}
 \draw[->,thick] (1.57,1.12)--(2.67,1.12);
\end{scope}
\end{tikzpicture}
\caption{For $n=3$, the local graph \eqref{eq:movinggraphs} at fixed $t$
projects onto the set (left)
$\mathcal P(t)=\{(y,\lambda)\in Y\times K_\lambda:
\lambda\ge\varphi(t,y)\}$ in the plane $x_0+T_{x_0}\Sigma(t_0)$.
The map $(y,\lambda)\mapsto(y,\lambda-\varphi(t,y))$ takes
$\{(y,\lambda)\in\mathcal P(t):\lambda<\varphi(t,y)+\eps\}$
(centre) onto $\DD=Y\times[0,\eps)$ (right). The solid curve
corresponds to $r=0$.}
\label{fig:graph}
\end{figure}

\begin{proof}
For a parametrization as in \eqref{eq:timechart} the derivative
$\partial_t(\pi\circ\hs)$ equals $1$. If $p\in\LL$, we also have
$\partial_t(\pi\circ\hbd)=1$. Hence \eqref{eq:rank} is necessary.

Conversely, suppose that \eqref{eq:rank} holds at $p=(t_0,x_0)\in\M$. Then
\begin{equation}\label{eq:kernels}
 \begin{aligned}
 \ker \dd(\pi|_\M)_p&=\{0\}\times T_{x_0}\Sigma(t_0),\\
 \ker \dd(\pi|_\LL)_p&=\{0\}\times T_{x_0}\partial\Sigma(t_0)
                              \qquad(p\in\LL).
 \end{aligned}
\end{equation}
Indeed, $x\mapsto(t_0,x)$ is $C^1$ from the section into $\M$
and from its boundary into $\LL$ by \eqref{eq:inv}. The differentials
are injective and take values in the respective kernels.
By \eqref{eq:rank} the kernel dimensions are $n-1$ and $n-2$,
which proves both equalities.

Suppose $p\in\LL$. In \eqref{eq:coordinates} for $\Sigma(t_0)$ we
take $N_0=\Ns(p)$ and choose $\nu_0$ to be one of the two unit normals
to $\Sigma(t_0)$ at $x_0$.
We verify the hypotheses of Lemma~\ref{lem:projection} for $\M$
with $d=n$ and $z=(t-t_0,y)$. A vector in $T_p\M$ with zero projection onto
$(t,y,\lambda)$ has zero time component. By \eqref{eq:kernels} its
spatial part belongs to $T_{x_0}\Sigma(t_0)$, where projection onto
$(y,\lambda)$ is injective. On $T_p\LL$ the same argument uses the
$y$-projection on $T_{x_0}\partial\Sigma(t_0)$. Both maps in
\eqref{eq:projrank} are therefore isomorphisms.

The vector $(0,N_0)$ is the unique vector in $T_p\M$ projecting to
$(0,1)$ in the $(z,\lambda)$ coordinates. There is a $C^1$ curve
$\gamma:[0,\delta)\to\Sigma(t_0)$ with $\gamma(0)=x_0$ and
$\gamma'(0)=N_0$. The curve $s\mapsto(t_0,\gamma(s))$ shows that
$(0,N_0)\in T_p^+\M$. By \eqref{eq:kernels} this vector is not in
$T_p\LL$, so it is inward.
Lemma~\ref{lem:projection} gives, in a product neighbourhood of $p$,
\begin{equation}\label{eq:movinggraphs}
 \mu=\psi(t,y,\lambda),\quad \lambda\ge\varphi(t,y)
 \qquad\text{on }\M,
\end{equation}
where $\lambda=\varphi(t,y)$ if and only if $(t,x)\in\LL$.
On a product $I\times Y\times K_\lambda$ in the projected variables
we put $r=\lambda-\varphi(t,y)$, as in Figure~\ref{fig:graph}.
For $I,Y$ and $\eps>0$ sufficiently small, $\varphi(t,y)+r\in K_\lambda$
on $I\times Y\times[0,\eps)$. This gives \eqref{eq:movingmap}.
In the coordinates \eqref{eq:coordinates} the inverse is
\[
 \hs^{-1}(t,x)=(t,y,\lambda-\varphi(t,y)),\qquad (t,x)\in\GG .
\]
The image $\GG$ is relatively open in $\M$ by \eqref{eq:pair}.
At $t=t_0$, \eqref{eq:center} holds in the spatial variables.

Now let $p\in\inter\M$. In an orthonormal frame
$(\tau_1,\ldots,\tau_{n-1},\nu_0)$ at $x_0$ with
$\tau_j\in T_{x_0}\Sigma(t_0)$, consider the projection onto time and
$T_{x_0}\Sigma(t_0)$,
\[
 \widehat\Pi(t,x)=\big(t,(x-x_0)\cdot\tau_1,\ldots,
                         (x-x_0)\cdot\tau_{n-1}\big).
\]
A vector in $T_p\M$ annihilated by the linear part of $\widehat\Pi$
has zero time component. By \eqref{eq:kernels} its spatial part belongs to
$T_{x_0}\Sigma(t_0)$ and is orthogonal to every $\tau_j$, so it
vanishes. Hence $\widehat\Pi|_\M$ has invertible differential at $p$.
As in the first step of the proof of Lemma~\ref{lem:projection}, it
has a local $C^k$ inverse $\hs$ on a product $I\times\DD$, with $\DD$
open in $\R^{n-1}$, whose image is relatively open in $\M$. The
spatial part of $\hs$ has the form \eqref{eq:interior}. We have
$D_\eta\psi(t_0,0)=0$ because
$\partial_{\eta_j}\sigma(t_0,0)\in T_{x_0}\Sigma(t_0)$.
\end{proof}

At $p\in\LL$ the second condition in \eqref{eq:rank} implies the
first since $T_p\LL\subset T_p\M$. The converse can fail. In a
local parametrization of $\M$, the time component may have a
nonzero derivative only in directions transverse to the face.
Example~\ref{ex:boundary} below exhibits this behaviour.
We first consider an interior point where the time component has
zero derivative in every direction.

\begin{example}\label{ex:interior}
\interlinepenalty=10000
For $t\in\R$ put $\Sigma(t)=\{(\sqrt[3]{t},z):z\in\R^{n-1}\}$.
The map $(a,z)\mapsto(a^3,a,z)$ embeds $\R^n$ smoothly onto the space-time graph $\M$.
All sections are smooth hyperplanes with constant normal $e_1$.
In these parameters $\dd(\pi|_\M)=3a^2\,\dd a$. At $a=0$ it
vanishes, although the embedding has rank $n$. In any parametrization
of the form \eqref{eq:timechart} near such a point, the first spatial
coordinate would have to be $\sqrt[3]{t}$, which is not differentiable
at zero. Thus \ass\textup{(i)} holds for every $k$, whereas
\textup{(ii)} fails exactly at the points of $\M$ with $t=0$.
\end{example}

\begin{example}\label{ex:boundary}
Let $\Sigma(t)=\{(x_1,0):x_1\ge\sqrt[3]{t}\}$ for $t\in\R$.
The map $(a,r)\mapsto(a^3-r,a,0)$ is a smooth embedding of
$\R\times[0,\infty)$ onto $\M$. Both the normal $e_2$ and the inward
co-normal $e_1$ are constant. In these parameters
$\dd(\pi|_\M)=3a^2\,\dd a-\dd r$ is nonzero everywhere, whereas
$\dd(\pi|_\LL)=3a^2\,\dd a$ vanishes at $a=0$. Thus
\ass\textup{(ii)} holds everywhere and \textup{(iii)} fails at the origin.

The same example in $\R^3$ is obtained by taking
$\Sigma(t)=\{(x_1,x_2,0):x_1\ge\sqrt[3]{t},\ x_2\in\R\}$. The
sections are orientable $C^2$ hypersurfaces with nonempty boundary,
$\M$ is a $C^1$ hypersurface with boundary $\LL$, and the spatial
unit normal is $C^1$ on $\M$. These are the hypotheses in
\cite[Appendix~A, Definition~1]{FMB}. Here even the
co-normal is constant, yet $\dd(\pi|_\LL)$ vanishes at $x_1=0$.
\end{example}

For a continuous local unit normal $n_\M=(n_\M^t,n_\M^x)$ of $\M$,
$\dd(\pi|_\M)_p=0$ if and only if $(1,0)$ is normal to $\M$ at $p$,
or equivalently $n_\M^x(p)=0$. Under \ass\textup{(ii)}
we may therefore take $\ns(p)=n_\M^x(p)/|n_\M^x(p)|$ by
\eqref{eq:kernels}. This nonvanishing condition appears explicitly
in \cite[Definition~2.1(i)]{BK}.

The conditions \eqref{eq:rank} can also be expressed by curves.
For $p=(t_0,x_0)\in\M$, a \emph{$C^1$ trajectory through $p$} is a
$C^1$ map $\gamma:I\to\R^n$ on an open interval $I\subset J$ about
$t_0$ such that $\gamma(t_0)=x_0$ and $\gamma(s)\in\Sigma(s)$ for
every $s\in I$. Thus $s\mapsto(s,\gamma(s))$ is a $C^1$ curve on $\M$
through $p$.

\begin{proposition}\label{prop:curves}
Suppose that \ass\textup{(i)} holds and let $p=(t_0,x_0)\in\M$.
\begin{enumerate}
\item If $\gamma$ is a $C^1$ trajectory through $p$, then
$(1,\gamma'(t_0))\in T_p\M$. If, in addition, $p\in\LL$, then
$(1,\gamma'(t_0))\in T_p\LL$.
\item A $C^1$ trajectory through $p$ exists if and only if
\eqref{eq:rank} holds at $p$.
\end{enumerate}
In particular, \ass\textup{(ii)} and \textup{(iii)} hold if and only
if a $C^1$ trajectory passes through every point of $\M$.
\end{proposition}

\begin{proof}
Let $(\DD,\GG,\rho)$ be a local parametrization of $\M$ at $p$ in the
sense of Section~\ref{sec:fixed}. Time need not be one of its
parameters. By \eqref{eq:inv}, $\xi(s)=\rho^{-1}(s,\gamma(s))$ is $C^1$
for $s$ near $t_0$, with $\xi(t_0)=0$. Differentiating
$(s,\gamma(s))=\rho(\xi(s))$ at $s=t_0$ gives
\[
 (1,\gamma'(t_0))=D\rho(0)\,\xi'(t_0)\in T_p\M .
\]
If $p\in\LL=\partial\M$, then $\DD$ is relatively open in $\mathbb H^n$,
and the last component of $\xi$ satisfies $\xi_n(s)\ge0=\xi_n(t_0)$ on
an open interval about $t_0$. Hence $\xi_n'(t_0)=0$, so that
$D\rho(0)\,\xi'(t_0)$ belongs to the image of
$D\rho_{\mathrm b}(0)$, where $\rho_{\mathrm b}$ is the restriction of
$\rho$ to the face. This image is $T_p\LL$, which proves \textup{(i)}.

If a $C^1$ trajectory through $p$ exists, then by \textup{(i)} the
space $T_p\M$ and, for $p\in\LL$, also $T_p\LL$ contain a vector with
time component~$1$. This is \eqref{eq:rank}. Conversely, if
\eqref{eq:rank} holds at $p$, Theorem~\ref{thm:time} gives a
parametrization of the form \eqref{eq:timechart} at $p$, and
$\gamma(s)=\sigma(s,0)$ is a $C^1$ trajectory through $p$.
\end{proof}

Assertion~\textup{(i)} holds even if the trajectory meets the
boundary only at time $t_0$. By Proposition~\ref{prop:curves}\textup{(ii)},
under \ass\textup{(i)} both
submersion conditions hold if $\Sigma(t)=\Phi(t,S_0)$ for all $t\in J$
with a fixed set $S_0$ and a map $\Phi:J\times S_0\to\R^n$ such that
$\Phi(\cdot,\xi)\in C^1(J;\R^n)$ for every $\xi\in S_0$. Indeed,
$s\mapsto\Phi(s,\xi)$ is then a $C^1$ trajectory through
$(t,\Phi(t,\xi))$. This applies to the time-dependent embeddings of a
reference manifold in \cite[Section~2.1]{EF}, provided they are $C^1$
in time, and to sections transported by a flow map. Moreover,
\textup{(iii)} follows from \textup{(ii)} where the boundary lies on a
fixed wall that the sections meet transversely
(Proposition~\ref{prop:wall}). In Example~\ref{ex:interior} no $C^1$
trajectory passes through a point of $\M$ with $t=0$. In
Example~\ref{ex:boundary} no $C^1$ trajectory passes through the
origin, although \ass\textup{(ii)} holds.

In Example~\ref{ex:interior} both $\M$ and the spatial unit normal
are $C^1$, as required by Kimura \cite[Definition~5.1]{Kimura}.
The sections are also orientable and $C^2$, so the example satisfies
the hypotheses of Bothe \cite[Definition~1]{Bothe}.
For $t\ne0$ the trajectories $s\mapsto(\sqrt[3]{s},z)$ show that
the normal speed defined in Section~\ref{sec:speeds}, taken with
respect to the normal $e_1$, equals $\tfrac13|t|^{-2/3}$. It is
unbounded as $t\to0$ and therefore has no continuous extension to
$\M$. Consequently the assertions in \cite[Theorem~5.5]{Kimura} and
\cite[Corollary~1]{Bothe}, that the normal speed is well defined and
continuous on $\M$, require \ass\textup{(ii)} in addition to the
hypotheses of the two definitions. Likewise, the graph
representation asserted in \cite[Proposition~5.2]{Kimura} fails at
$t=0$. In any spatial frame it would give a parametrization with
time as its first coordinate. With \ass\textup{(ii)}, the
representation follows from Theorem~\ref{thm:time} and
Theorem~\ref{thm:first} below for $k=1$ and $\LL=\varnothing$.

The same issue arises in our joint work with Fricke
\cite[Lemma~A.1]{FKB}. In the proof, the
argument for equation~(A.2) infers a nonzero derivative of the time
component from injectivity of the parametrizing map. The embedding
in Example~\ref{ex:interior} is injective, but the derivative of
its time component vanishes at $a=0$. The missing hypothesis at an
interior point $p$ is $\dd(\pi|_\M)_p\ne0$.

\section{Regularity}\label{sec:regularity}

We work under \ass. For the spatial part $\sigma$ of $\hs$ in
\eqref{eq:timechart}, $D_\eta^\ell\sigma$ denotes its derivative
of order $\ell$ at fixed time. The assertion $D_\eta^\ell\sigma\in C^k$
refers to all components jointly in $(t,\eta)$, including the face
if present.

For $k=1$, the existence of $C^2$ parametrizations of each section
does not imply joint continuity of $D_\eta^2\sigma$, as the next
example shows. Even if $D_\eta^2\sigma$ is jointly continuous,
$D_\eta\sigma$ need not be jointly $C^1$. The mixed derivative
$\partial_t D_\eta\sigma$ may fail to be continuous
(Example~\ref{ex:speeds} in Section~\ref{sec:speeds}).

\begin{example}\label{ex:curves}
Let $\Sigma(t)$ be the graph of $f(t,\cdot)$ in $\R^2$, where
\[
 f(t,y)=\frac{t^2 y^2}{t^2+y^2}\quad\big((t,y)\ne(0,0)\big),\qquad
 f(0,0)=0 .
\]
The function is smooth off the origin and homogeneous of degree two,
hence jointly $C^1$. All sections are smooth, but
$\partial_y^2 f(t,0)=2$ for $t\ne0$ and $\partial_y^2 f(0,0)=0$.
Since $\partial_y f(t,0)=0$, the curvature $\kappa(t)$ of $\Sigma(t)$
at $(0,0)$ equals $|\partial_y^2 f(t,0)|$. Thus $t\mapsto\kappa(t)$
is discontinuous at zero.

Suppose a local parametrization $(I\times\DD,\GG,\hs)$ of the form
\eqref{eq:timechart} at $(0,(0,0))$ has jointly continuous second
spatial derivatives. For small $|t|$ define $\eta(t)$
by $(t,\eta(t))=\hs^{-1}(t,(0,0))$. This is possible since $\GG$
is relatively open, and $\eta$ is continuous. Identifying derivatives
in the single spatial parameter with vectors in $\R^2$, we have
\[
 \kappa(t)=
 \frac{|\det(D_\eta\sigma(t,\eta(t)),D_\eta^2\sigma(t,\eta(t)))|}
      {|D_\eta\sigma(t,\eta(t))|^3}.
\]
The denominator is positive. Joint continuity of $D_\eta^2\sigma$
would imply continuity of $t\mapsto\kappa(t)$ at zero. Hence no
such parametrization has jointly continuous second spatial derivatives.
\end{example}

\begin{proposition}\label{prop:slicewise}
Let $(I\times\DD,\GG,\hs)$ be a parametrization with spatial part
$\sigma$ given by \eqref{eq:movingmap} or \eqref{eq:interior}.
If, for some $t\in I$ and $m\ge k$, the section $\Sigma(t)$ is of
class $C^m$ up to the boundary, then $\sigma(t,\cdot)$ is of class
$C^m$ on $\DD$.
\end{proposition}

\begin{proof}
In \eqref{eq:movingmap} let $\Pi=(\Pi_y,\Pi_\lambda)$ be the
projection onto the coordinates $(y,\lambda)$ of
\eqref{eq:coordinates} in the frame of Theorem~\ref{thm:time},
that is,
\[
 \Pi_y(x)=\big((x-x_0)\cdot\tau_1,\ldots,(x-x_0)\cdot\tau_{n-2}\big),
 \qquad \Pi_\lambda(x)=(x-x_0)\cdot N_0 .
\]
For any $t\in I$ the map
\[
   (\Pi\circ\sigma(t,\cdot))(y,r)=(y,\varphi(t,y)+r)
\]
is injective with continuous inverse $(y,\lambda)\mapsto
(y,\lambda-\varphi(t,y))$. Its derivative is triangular with
diagonal entries equal to $1$. Thus $\Pi|_{\Gamma_t}$ is a
homeomorphism onto its image and its differential restricts to
an isomorphism on each $T_x\Sigma(t)$ for $x\in\Gamma_t$.

Write $\Psi_t=(\Pi|_{\Gamma_t})^{-1}$. Let $(\DD',\Gamma',\rho)$
be a $C^m$ parametrization of $\Sigma(t)$ at $x\in\Gamma_t$ with
$\Gamma'\subset\Gamma_t$. For a local $C^m$ extension
$\widetilde\rho$, the derivative of $\Pi\circ\widetilde\rho$ at
zero is invertible.
The inverse function theorem therefore gives a local $C^m$ extension
$\widetilde\rho\circ(\Pi\circ\widetilde\rho)^{-1}$ of $\Psi_t$ at
$\Pi(x)$, also when $x$ is a boundary point.

On $\Gamma_t\cap\partial\Sigma(t)$ the projection $\Pi_y$ has
inverse $\Phi_t=\sbd(t,\cdot)$ since
$\Pi_y\circ\sbd(t,\cdot)=\Id_Y$. The same argument
applied to the $C^m$ boundary gives $\Phi_t\in C^m$.
Consequently $\varphi(t,\cdot)=\Pi_\lambda\circ\Phi_t$ is $C^m$,
and so is $\sigma(t,\cdot)$ by
$\sigma(t,y,r)=\Psi_t(y,\varphi(t,y)+r)$.
For \eqref{eq:interior}, $\sigma(t,\cdot)$ itself is the inverse of
the projection onto $\eta$ restricted to $\Gamma_t$. The argument
for $\Psi_t$ applies directly.
\end{proof}

In particular, suppose that \ass\textup{(i)} holds with $k=1$ and
each section is $C^2$. If $\dd(\pi|_\M)_p\ne0$ at an interior point
$p$, Theorem~\ref{thm:time} and Proposition~\ref{prop:slicewise}
give a $C^1$ parametrization near $p$ for which each
$\sigma(t,\cdot)$ is $C^2$. This proves the assertion of
\cite[Lemma~A.1]{FKB} under the additional
hypothesis on $\dd(\pi|_\M)_p$.

\begin{example}\label{ex:change}
Let $\Sigma(t)=S=\R\times\{0\}$ for all $t\in J$. Set $\DD=(-1,1)$ and define
$\rho:\DD\to S$ by $\rho(\xi)=(\xi+\xi|\xi|^{1/2},0)$. The
first component has derivative $1+\tfrac32|\xi|^{1/2}$. Hence
$(\DD,\rho(\DD),\rho)$ is a $C^1$ local parametrization of $S$,
but $\rho$ is not twice differentiable at zero. Then
$\hs(t,\xi)=(t,\rho(\xi))$ defines a $C^1$ parametrization
$(J\times\DD,J\times\rho(\DD),\hs)$ of $\M=J\times S$ of the form
\eqref{eq:timechart}. Every section is the smooth line $S$, yet
$\sigma(t,\cdot)=\rho$ is not $C^2$. Hence the conclusion of
Proposition~\ref{prop:slicewise} is specific to the parametrizations
\eqref{eq:movingmap} and \eqref{eq:interior}. An arbitrary
parametrization of the form \eqref{eq:timechart} need not inherit
the regularity of the sections.
\end{example}

\Needspace{9\baselineskip}
\begin{theorem}\label{thm:first}
Under \ass\ the following statements are equivalent.
\begin{enumerate}
\item $\ns\in C^k(\M;\R^n)$ and $\Ns\in C^k(\LL;\R^n)$.
\item At every point there is a local parametrization
$(I\times\DD,\GG,\hs)$ as in \eqref{eq:timechart} such that
\[
                  \sigma,\ D_\eta\sigma\in C^k(I\times\DD).
\]
\end{enumerate}
In this case, the spatial part $\sigma$ of $\hs$ in
\eqref{eq:movingmap} and \eqref{eq:interior} has this regularity
locally. In particular, each $\Sigma(t)$ is of class $C^{k+1}$ up to
the boundary.
\end{theorem}

\begin{proof}
Suppose \textup{(i)} holds. For the parametrization given by
\eqref{eq:movingmap} we put
$q=\ns\circ\hs$ and, on the face, $c=\Ns\circ\hbd$.
Both fields are jointly $C^k$. We define $L_e$ by \eqref{eq:lift}
with $q(t,\eta)$ in place of $q(\eta)$. We choose the spatial
unit normal $\ns$ so that $q(t_0,0)=\nu_0$. By continuity
$q(t,\eta)\cdot\nu_0>0$ near $(t_0,0)$.
Each $L_e$ is jointly $C^k$. At fixed $t$ the identities \eqref{eq:columns}--\eqref{eq:edge}
use only the fixed frame, the graph form and orthogonality. Thus for
$1\le j\le n-2$ we have
\begin{equation}\label{eq:timeedge}
 \partial_{y_j}\varphi(t,y)=
 -\frac{c(t,y)\cdot L_{\tau_j}(t,y,0)}
       {c(t,y)\cdot L_{N_0}(t,y,0)} .
\end{equation}
As in \eqref{eq:conormal}, the denominator is the length of the
component of $\partial_r\sigma(t,y,0)$ orthogonal to the boundary.
It is positive. Hence $D_y\varphi$ is jointly $C^k$. The formulas for $\partial_r\sigma$ and
$\partial_{y_j}\sigma$ in \eqref{eq:columns} now prove \textup{(ii)}. For $n=2$ only
$\partial_r\sigma=L_{N_0}$ is needed. In the interior, \eqref{eq:interior}
gives $\partial_{\eta_j}\sigma=L_{\tau_j}$.

Conversely, suppose \textup{(ii)} holds. Let $E=D_\eta\sigma$
and choose $\nu_0$ to be one of the two unit normals to $\Sigma(t_0)$
at $x_0$. The projection $P_E$ in \eqref{eq:proj} is jointly $C^k$.
At a boundary point we also put
\[
 F=D_y\sbd,\qquad B(t,y)=\partial_r\sigma(t,y,0),
\]
with $P_F=0$ if $n=2$. We define the maps $q$ and, on the face, $c$ by
\begin{equation}\label{eq:recover}
 q=\frac{(\Id-P_E)\nu_0}{|(\Id-P_E)\nu_0|},\qquad
 c=\frac{(\Id-P_F)B}{|(\Id-P_F)B|}.
\end{equation}
At $(t_0,0)$ the first numerator equals $\nu_0$, so its length is
positive near $(t_0,0)$. The second numerator is nonzero by the full
rank of $E$. Thus both maps are jointly $C^k$. The field
$q\circ\hs^{-1}$ is a spatial unit normal on $\GG$. By
\eqref{eq:conormal}, $c\circ\hbd^{-1}$ is the inward unit co-normal.
This proves \textup{(i)}. Their restrictions to a fixed time are
$C^k$ in the section parameters, so Proposition~\ref{prop:static}
applies to the $C^k$ sections given by Theorem~\ref{thm:time}.
\end{proof}

For $n=2$ the co-normal condition in Theorem~\ref{thm:first}\textup{(i)} follows from
$\ns\in C^k(\M;\R^2)$. Indeed, if $\mathcal R$ denotes rotation by $\pi/2$,
then $\Ns(p)=\pm\mathcal R\ns(p)$ at each endpoint. The sign is locally
constant since $\Ns$ is continuous by \eqref{eq:conormal} applied
to the sections of \eqref{eq:timechart}.

For a differentiable field $f$ on a $C^1$ submanifold $S\subset\R^n$,
$(\nabla_S f)(x)$ denotes its differential on $T_xS$ extended by
zero on $(T_xS)^\perp$.
For a scalar field $f$ we identify the differential with the unique
vector $\nabla_S f(x)\in T_xS$ satisfying
$\nabla_S f(x)\cdot\tau=\dd f_x(\tau)$ for every $\tau\in T_xS$,
as in \cite[Definition~2.3]{DE}. For a vector field we use the matrix
of the extended differential, without projecting its values.

A field $A$ on $\M$ is \emph{spatially differentiable} if
$A(t,\cdot)$ is differentiable on $\Sigma(t)$ for each $t$.
For a field $A$ on $\LL$ we use the same definition with
$\partial\Sigma(t)$ in place of $\Sigma(t)$. We set, respectively,
\[
 (\gradS A)(t,x)=\nabla_{\Sigma(t)}(A(t,\cdot))(x),\qquad
 (\gradB A)(t,x)=\nabla_{\partial\Sigma(t)}(A(t,\cdot))(x).
\]
For scalar fields we call $\gradS A$ the \emph{surface gradient} and
$\gradB A$ the \emph{boundary gradient}. The gradients $\nabla_\eta$
and $\nabla_y$ in parameter space are column vectors.

In a parametrization of the form \eqref{eq:timechart} put
$E=D_\eta\sigma$, $q=\ns\circ\hs$ and, on the face,
$F=D_y\sbd$, $c=\Ns\circ\hbd$.
For a spatially differentiable vector field $A$ on $\M$ the chain
rule gives
\begin{equation}\label{eq:tangentdiff}
 \begin{aligned}
 D_\eta(A\circ\hs)&=((\gradS A)\circ\hs)E,\\
 (\gradS A)\circ\hs&=D_\eta(A\circ\hs)\,E^\dagger,\qquad
 E^\dagger=(E^\trp E)^{-1}E^\trp .
 \end{aligned}
\end{equation}
Indeed, $E E^\dagger$ projects orthogonally onto $T_x\Sigma(t)$, where
$x=\sigma(t,\eta)$, and $(\gradS A)(t,x)$ vanishes on the orthogonal
complement.
For a field on $\LL$ the corresponding identities involve
$\gradB,\hbd,D_y,F$ in place of $\gradS,\hs,D_\eta,E$.
If $n=2$, the spatial differential on the boundary is the zero map.

\Needspace{10\baselineskip}
\begin{theorem}\label{thm:second}
Suppose the equivalent conditions of Theorem~\ref{thm:first} hold.
Then the following statements are equivalent.
\begin{enumerate}
\item $\gradS\ns\in C^k(\M;\R^{n\times n})$ and
      $\gradB\Ns\in C^k(\LL;\R^{n\times n})$.
\item At every point there is a local parametrization
$(I\times\DD,\GG,\hs)$ as in \eqref{eq:timechart} such that
\[
           \sigma,\ D_\eta\sigma,\ D_\eta^2\sigma\in C^k(I\times\DD).
\]
\end{enumerate}
Under these conditions the spatial part $\sigma$ of $\hs$ in
\eqref{eq:movingmap} and \eqref{eq:interior} has this regularity
locally. Each section is of class $C^{k+2}$ up to the boundary.
\end{theorem}

\begin{proof}
For the parametrization given by \eqref{eq:movingmap},
Theorem~\ref{thm:first} gives joint $C^k$ regularity of
$E=D_\eta\sigma$ and $F=D_y\sbd$ defined before
\eqref{eq:tangentdiff}.
Under \textup{(i)}, \eqref{eq:tangentdiff} gives
\[
 D_\eta q=((\gradS\ns)\circ\hs)E,\qquad
 D_y c=((\gradB\Ns)\circ\hbd)F .
\]
Hence both derivatives are jointly $C^k$. Differentiation of
\eqref{eq:lift} in $\eta$ now gives $D_\eta L_e\in C^k$.
Differentiating \eqref{eq:timeedge} in $y$ yields
$D_y^2\varphi\in C^k$. Consequently the spatial derivatives of the
right-hand sides of \eqref{eq:columns} are jointly $C^k$. This proves
the assertion at boundary points. At interior points the formula
for $D_\eta L_e$ suffices.

Conversely, consider a parametrization as in \textup{(ii)}.
Since $D_\eta E=D_\eta^2\sigma$ is jointly $C^k$, so are the
$y$-derivatives of $F$ and of $B=\partial_r\sigma(\cdot,\cdot,0)$
from the proof of Theorem~\ref{thm:first}, obtained by restriction
to $r=0$.
The right-hand sides of \eqref{eq:recover} are smooth functions
of the indicated matrices and vectors on the set where the ranks
are full and the denominators nonzero. The chain rule gives
$D_\eta q,D_y c\in C^k$. Now \eqref{eq:tangentdiff} and its boundary
counterpart imply \textup{(i)}. At fixed $t$, the derivatives of
$\sigma(t,\cdot)$ up to order $k+2$ extend continuously to the face.
Lemma~\ref{lem:extension}\textup{(i)} with $m=k+2$ gives the result.
\end{proof}

By \eqref{eq:movinggraphs}, $\M$ determines the height function
$\psi$ only where $\lambda\ge\varphi(t,y)$. The following corollary gives an extension
to an open neighbourhood with the same regularity.

\begin{corollary}\label{cor:height}
Let $s\in\{1,2\}$. Assume the equivalent conditions of
Theorem~\ref{thm:first} if $s=1$ and of Theorem~\ref{thm:second}
if $s=2$. Let $p=(t_0,x_0)\in\LL$. On sufficiently small open
product neighbourhoods of $(t_0,0,0)$ and $(t_0,0)$, respectively,
the functions $\psi$ and $\varphi$ in \eqref{eq:movingmap} can be
chosen so that
\[
          D_{(y,\lambda)}^\ell\psi\in C^k,\qquad
          D_y^\ell\varphi\in C^k\qquad (0\le \ell\le s)
\]
jointly in all their arguments.
\end{corollary}

\begin{proof}
The assertions for $\varphi$ follow from \eqref{eq:timeedge} and,
for $s=2$, its first derivatives in $y$. The function
$u=\nu_0\cdot(\sigma-x_0)$ satisfies $D_{(y,r)}^\ell u\in C^k$ for
$0\le \ell\le s$. Lemma~\ref{lem:extension}\textup{(ii)} with $m=k+s$
gives an extension $\widetilde u$ with the same properties.
Since $\varphi(t_0,0)=0$, we may choose an open product neighbourhood
of $(t_0,0,0)$ on which $-\eps/(m+1)<\lambda-\varphi(t,y)<\eps$.
There we define
\[
        \psi(t,y,\lambda)=\widetilde u(t,y,\lambda-\varphi(t,y)).
\]
For $\lambda\ge\varphi(t,y)$ this agrees with \eqref{eq:movingmap}.
By the chain rule each spatial derivative of order $\ell\le s$ is a
sum of products of spatial derivatives of $\widetilde u$ and $\varphi$
of orders at most $\ell$. Evaluation at $(t,y,\lambda-\varphi(t,y))$
and $(t,y)$, respectively, preserves their joint $C^k$ regularity.
\end{proof}

\section{Intrinsic speeds}\label{sec:speeds}

\subsection*{Normal and co-normal speeds}

We assume \ass\ with $k=1$ throughout this subsection.
We choose a continuous $\ns$ locally and retain the notation
$\M$, $\LL$ and $\Sigma(t)$ for the restrictions.
The co-normal $\Ns$ is continuous by \eqref{eq:conormal} applied to
the sections of \eqref{eq:timechart}.

For $p=(t,x)\in\M$, choose $(1,v)\in T_p\M$ and set
\begin{equation}\label{eq:V}
                   \Vs(p)=v\cdot\ns(p).
\end{equation}
For $p\in\LL$, choose $(1,v_{\LL})\in T_p\LL$ and set
\begin{equation}\label{eq:W}
                   \Ws(p)=v_{\LL}\cdot\Ns(p).
\end{equation}
The choices are possible by \eqref{eq:rank}. Two choices of $v$
differ by a vector tangent to $\Sigma(t)$, and two choices of
$v_{\LL}$ differ by a vector tangent to $\partial\Sigma(t)$,
by \eqref{eq:kernels}. This proves that the \emph{normal speed}
$\Vs$ of $\Sigma$ and the \emph{co-normal speed} $\Ws$ of its boundary
are well defined. Replacing $\ns$ by $-\ns$ changes the sign of
$\Vs$ and leaves $\Ws$ unchanged.

The normal speed alone does not determine the motion of the boundary. Let
$\Sigma(t)$ be the closed disc in a fixed plane in $\R^3$ with fixed
centre $x_c$ and radius $R(t)$, where $R\in C^1(J;(0,\infty))$.
For $(1,v)\in T_p\M$ the vector $v$ is parallel to the plane,
so $\Vs\equiv0$. At $x=x_c+R(t)e$, with $e$
a unit vector parallel to the plane, we have $\Ns(t,x)=-e$.
The curve $s\mapsto(s,x_c+R(s)e)$ in $\LL$ has derivative
$(1,R'(t)e)$ at $s=t$. Hence $\Ws(t,x)=-R'(t)$ by
\eqref{eq:W}. Alphonse, Elliott and Stinner
\cite[Remarks~2.2 and~2.3]{AES} discuss both velocity components
and the case of a domain in a fixed hyperplane.

With all fields evaluated at $p$, the orthogonal decompositions of
the tangent spaces are
\begin{equation}\label{eq:decomposition}
 \begin{aligned}
 T_p\M&=\operatorname{span}\{(1,\Vs\ns)\}
                  \oplus\big(\{0\}\times T_x\Sigma(t)\big),\\
 T_p\LL&=\operatorname{span}\{(1,\Vs\ns+\Ws\Ns)\}
                  \oplus\big(\{0\}\times T_x\partial\Sigma(t)\big)
                       \qquad(p\in\LL).
 \end{aligned}
\end{equation}
The first equality follows by subtracting the tangential component
of $v$ in \eqref{eq:V} using \eqref{eq:kernels}. At a boundary
point $v_{\LL}$ is also admissible in \eqref{eq:V}. Removing
its projection onto $T_x\partial\Sigma(t)$ gives the second equality.
The second line of \eqref{eq:decomposition} corresponds to the
decomposition of the boundary velocity of a subsurface in $\R^3$ by
Cermelli, Fried and Gurtin \cite[equation~(3.8)]{CFG}. For
comparison of the sign conventions we note that these authors use
the outward co-normal $-\Ns$. The coefficient of that vector is
therefore $-\Ws$.

We choose the unit normal $n_\M=(n_\M^t,n_\M^x)$ to the space-time
graph so that $n_\M^x(p)\cdot\ns(p)>0$. Orthogonality to the two
summands in the first line of \eqref{eq:decomposition} gives
\[
        n_\M(p)=\frac{(-\Vs(p),\ns(p))}{\sqrt{1+\Vs(p)^2}},\qquad
        \Vs(p)=-\frac{n_\M^t(p)}{|n_\M^x(p)|},
\]
in agreement with \cite[Definition~2.2]{BK} in the boundaryless case.

For a local parametrization $(I\times\DD,\GG,\hs)$ as in
\eqref{eq:timechart}, put $q=\ns\circ\hs$ and, at boundary points,
$c=\Ns\circ\hbd$. Then
\begin{equation}\label{eq:speedpullback}
    \Vs\circ\hs=\partial_t\sigma\cdot q,\qquad
    \Ws\circ\hbd=\partial_t\sbd\cdot c
\end{equation}
by differentiation at fixed spatial parameters, with the second
identity on the boundary. Thus the speeds are continuous.

Both speeds can be derived from trajectories. Let $\gamma$ be a
$C^1$ trajectory through \mbox{$p=(t,x)\in\M$} in the sense of
Section~\ref{sec:moving}. By
Proposition~\ref{prop:curves}\textup{(i)}, $v=\gamma'(t)$ is
admissible in \eqref{eq:V} and, if $p\in\LL$, also in \eqref{eq:W}.
Hence
\[
 \gamma'(t)\cdot\ns(p)=\Vs(p),\qquad
 \gamma'(t)\cdot\Ns(p)=\Ws(p)\quad\text{if }p\in\LL .
\]
The first identity is the description of the normal speed by curves
used in \cite{FKB,Kimura}. At $p\in\LL$ both identities hold even
if the trajectory meets the boundary only at time $t$.
Conversely, in a boundary parametrization centred at $p$,
every $(1,v_{\LL})\in T_p\LL$ has the form $D\hbd(t,0)(1,w)$
for some $w\in\R^{n-2}$ and is the derivative at $s=t$ of the
curve $s\mapsto\hbd(s,(s-t)w)$.
Thus there is a $C^1$ trajectory $\gamma$ through $p\in\LL$ with
$\gamma'(t)=\Vs(p)\ns(p)$ if and only if $\Ws(p)=0$.

For hypersurfaces without boundary, spatial differentiability of the
normal speed and continuity of its surface gradient are stated in
\cite[Theorem~5.5]{Kimura} and \cite[Corollary~1]{Bothe}.
As shown after Proposition~\ref{prop:curves}, both statements
require \ass\textup{(ii)}.
Kimura's proof uses the local graph representation in
\cite[Proposition~5.2]{Kimura}. In \eqref{eq:speedpullback} a formal
spatial differentiation would introduce mixed second derivatives of
$\sigma$. If $\sigma$ and $q$ were $C^2$, differentiating
$\partial_{\eta_j}\sigma\cdot q=0$ in $t$ would give
$\partial_t\partial_{\eta_j}\sigma\cdot q
=-\partial_{\eta_j}\sigma\cdot\partial_t q$, and the product rule
would yield \eqref{eq:cancel} below. The next lemma uses orthogonality
to avoid assuming that these derivatives exist, including at the
boundary.

\begin{lemma}\label{lem:diff}
Let $I$ be an open interval and $d\ge1$. Let $\DD$ be open in
$\R^d$ or of the form $\DD=Y\times[0,\eps)$ with $Y\subset\R^{d-1}$
open and $\eps>0$. Suppose $X,Q\in C^1(I\times\DD;\R^n)$ satisfy
\[
 \partial_{\xi_j}X(t,\xi)\cdot Q(t,\xi)=0
 \quad\text{for all }(t,\xi)\in I\times\DD,\quad j=1,\ldots,d .
\]
For $\zeta=\partial_t X\cdot Q$ we have
$\zeta(t,\cdot)\in C^1(\DD)$ for every $t\in I$, and
$D_\xi\zeta$ is jointly continuous on $I\times\DD$. More precisely,
\begin{equation}\label{eq:cancel}
 \partial_{\xi_j}\zeta=\partial_t X\cdot\partial_{\xi_j}Q
                  -\partial_{\xi_j}X\cdot\partial_t Q ,
 \qquad j=1,\ldots,d .
\end{equation}
\end{lemma}

\begin{proof}
Fix $j\in\{1,\ldots,d\}$. For $h\ne0$ with $t,t+h\in I$ put
$\delta_h Z(t,\xi)=(Z(t+h,\xi)-Z(t,\xi))/h$ for $Z=X,Q$.
By orthogonality at both times,
\[
 \partial_{\xi_j}(\delta_h X\cdot Q)(t,\xi)
  =\delta_h X(t,\xi)\cdot\partial_{\xi_j}Q(t,\xi)
   -\partial_{\xi_j}X(t+h,\xi)\cdot\delta_h Q(t,\xi).
\]
Indeed, the term $\partial_{\xi_j}X(t,\xi)\cdot Q(t,\xi)$ vanishes,
and in $\partial_{\xi_j}X(t+h,\xi)\cdot Q(t,\xi)$ we may replace
$Q(t,\xi)$ by $Q(t,\xi)-Q(t+h,\xi)$.

Denote the right-hand side of \eqref{eq:cancel} by $\mathcal F_j$.
On each compact subset of $I\times\DD$, $\delta_h X\cdot Q$
converges uniformly to $\zeta$ and its displayed derivative converges
uniformly to $\mathcal F_j$, since $X,Q$ are $C^1$. For any segment from $\xi$
to $\xi+s e_j$ contained in $\DD$, integration followed by passage
to the limit gives
\[
 \zeta(t,\xi+s e_j)-\zeta(t,\xi)
       =\int_0^s \mathcal F_j(t,\xi+s' e_j)\,\dd s' .
\]
Dividing by $s$ and letting $s\to0$ proves \eqref{eq:cancel},
with the right derivative for $j=d$ at $\xi_d=0$ in the second
case. All $\mathcal F_j$ are continuous. At fixed $t$,
Lemma~\ref{lem:extension}\textup{(i)} with $m=1$ gives the asserted
$C^1$ extension across the face when present.
\end{proof}

\begin{proposition}\label{prop:grad}
Under \ass\ with $k=1$ we have the following.
\begin{enumerate}
\item If $\ns\in C^1(\M;\R^n)$, then $\Vs(t,\cdot)\in C^1(\Sigma(t))$
for every $t\in J$ and $\gradS\Vs\in C(\M;\R^n)$.
\item If $\Ns\in C^1(\LL;\R^n)$, then
$\Ws(t,\cdot)\in C^1(\partial\Sigma(t))$ for every $t\in J$ and
$\gradB\Ws\in C(\LL;\R^n)$.
\end{enumerate}
\end{proposition}

\begin{proof}
For \textup{(i)} let $(I\times\DD,\GG,\hs)$ be a local
parametrization as in \eqref{eq:timechart}. The columns of
$E=D_\eta\sigma$ are orthogonal to $q=\ns\circ\hs$.
Lemma~\ref{lem:diff} with $(X,Q)=(\sigma,q)$ and $\xi=\eta$
applies to $\Vs\circ\hs=\partial_t\sigma\cdot q$ by
\eqref{eq:speedpullback}. This proves the $C^1$ assertion on each
section. The scalar form of \eqref{eq:tangentdiff} gives
\[
  (\gradS\Vs)\circ\hs=E(E^\trp E)^{-1}\nabla_\eta(\Vs\circ\hs).
\]
All factors are continuous.

For \textup{(ii)} with $n>2$, the columns of $F=D_y\sbd$
are orthogonal to $c=\Ns\circ\hbd$. Lemma~\ref{lem:diff} now applies
with $(X,Q)=(\sbd,c)$ and $\xi=y$ to
$\Ws\circ\hbd=\partial_t\sbd\cdot c$. Thus
$\Ws(t,\cdot)$ is $C^1$ on $\partial\Sigma(t)$ for each $t$ and
\[
  (\gradB\Ws)\circ\hbd=F(F^\trp F)^{-1}\nabla_y(\Ws\circ\hbd)
\]
is continuous. For $n=2$, $\partial\Sigma(t)$ is discrete for each
$t$, so $\gradB\Ws$ vanishes identically.
\end{proof}

At $p\in\LL$ the inward co-normal derivative of the normal speed is
$(\gradS\Vs)(p)\cdot\Ns(p)$. Under the hypothesis of
Proposition~\ref{prop:grad}\textup{(i)}, both factors are continuous
on $\LL$. In particular, the first term on the right-hand side
of the kinematic equation \eqref{eq:kinematic} below is continuous
along the moving contact line.

\begin{example}\label{ex:speeds}
In dimension three a constant co-normal does not ensure spatial
differentiability of the normal speed. Likewise, a constant normal
does not ensure spatial differentiability of the co-normal speed.
For both families we use $g:\R^2\to\R$ defined by
\[
             g(t,y)=t(y^2+|t|)^{1/4}.
\]
All functions $g(t,\cdot)$ are smooth. For $t\ne0$ and $y\in\R$ write
$\omega=y^2+|t|$. Then
\[
 \partial_y g(t,y)=\frac{ty}{2\omega^{3/4}},\quad
 \partial_y^2 g(t,y)=\frac{t(2|t|-y^2)}{4\omega^{7/4}},\quad
 \partial_t g(t,y)=\omega^{1/4}+\frac{|t|}{4\omega^{3/4}} .
\]
At $t=0$ we have $\partial_y g(0,y)=\partial_y^2 g(0,y)=0$ and
$\partial_t g(0,y)=|y|^{1/2}$. The estimates
$|\partial_y g(t,y)|\le |t|^{3/4}/2$ and
$|\partial_y^2 g(t,y)|\le |t|^{1/4}/2$ give joint continuity of
both spatial derivatives. Also $|\partial_t g(t,y)|\le5\omega^{1/4}/4$
for $t\ne0$, so $g$ is jointly $C^1$. The function
$\partial_t g(0,\cdot)$ is not locally Lipschitz at zero.

Let $J=\R$, $\DD=\R\times[0,\infty)$ and define two maps on $J\times\DD$ by
\[
 \sigma_1(t,y,r)=(y,r,g(t,y)),\qquad
 \sigma_2(t,y,r)=(y,g(t,y)+r,0).
\]
For $i=1,2$ let $\Sigma_i(t)$ be the image of $\sigma_i(t,\cdot)$.
We denote the space-time graph of $\Sigma_i$ by $\M_i$ and set
$\hs_i(t,y,r)=(t,\sigma_i(t,y,r))$.

Both triples $(J\times\DD,\M_i,\hs_i)$ restrict to parametrizations
of the form \eqref{eq:timechart} at the origin. In both cases $y=x_1$.
We have $r=x_2$ for $i=1$ and $r=x_2-g(t,x_1)$ for $i=2$, so both
inverses are $C^1$. The spatial parts $\sigma_1$ and $\sigma_2$ have
jointly continuous second spatial derivatives. Both families satisfy
\ass\ with $k=1$.

In the first family $\Ns\equiv e_2$ and $\Ws\equiv0$.
Choosing $\ns$ with $\ns\cdot e_3>0$, we obtain at $p=\hs_1(t,y,r)$
\[
       \ns(p)=\frac{(-\partial_y g(t,y),0,1)}{\sqrt{1+(\partial_y g(t,y))^2}},\qquad
       \Vs(p)=\frac{\partial_t g(t,y)}{\sqrt{1+(\partial_y g(t,y))^2}} .
\]
Thus $\Vs(\hs_1(0,y,r))=|y|^{1/2}$. In the second family
$\ns\equiv e_3$ and $\Vs\equiv0$. At $p=\hs_2(t,y,0)$ we have
\[
       \Ns(p)=\frac{(-\partial_y g(t,y),1,0)}{\sqrt{1+(\partial_y g(t,y))^2}},\qquad
       \Ws(p)=\frac{\partial_t g(t,y)}{\sqrt{1+(\partial_y g(t,y))^2}} .
\]
Hence $\Ws(\hs_2(0,y,0))=|y|^{1/2}$. Thus $\Vs(0,\cdot)$ on
$\Sigma_1(0)$ and $\Ws(0,\cdot)$ on $\partial\Sigma_2(0)$ are
not locally Lipschitz at the origin.

Let $q=\ns\circ\hs_1$ in the first family and
$c=\Ns\circ\widehat\sigma_{2,\mathrm b}$ in the second, where
$\widehat\sigma_{2,\mathrm b}(t,y)=\hs_2(t,y,0)$. For $y\ne0$,
\[
 \partial_t(e_1\cdot q)(0,y,0)=\partial_t(e_1\cdot c)(0,y)
   =-\partial_t\partial_y g(0,y)=-\frac{\operatorname{sgn}(y)}{2|y|^{1/2}} .
\]
Thus $\ns$ in the first family and $\Ns$ in the second fail to be
$C^1$ in any neighbourhood of the origin. By Theorem~\ref{thm:first}
neither family admits a parametrization \eqref{eq:timechart} near
the origin with $D_\eta\sigma$ jointly $C^1$, although
$D_\eta^2\sigma_i$ is jointly continuous for $i=1,2$.
\end{example}

\subsection*{A fixed wall}

Let $H\subset\R^n$ be a fixed $C^1$ hypersurface without boundary,
which we call the \emph{wall}. We say that $H$ and $\Sigma(t)$
intersect \emph{transversely} at
$x\in H\cap\Sigma(t)$ if $T_xH+T_x\Sigma(t)=\R^n$, equivalently
$T_xH\ne T_x\Sigma(t)$. For vectors $v,w\in\R^n$ we use the notation
$(v\otimes w)z=(w\cdot z)v$.

\Needspace{11\baselineskip}
\begin{proposition}\label{prop:wall}
Suppose that \ass\textup{(i)} and \textup{(ii)} hold for $k\ge1$.
Let $p_0\in\LL$ and let $\mathcal U$ be an open neighbourhood of
$p_0$ in $J\times\R^n$ with $\LL\cap\mathcal U\subset J\times H$.
Assume that $H$ and $\Sigma(t)$ intersect transversely at $x$ for
every $(t,x)\in\LL\cap\mathcal U$. Then
\[
             \dd(\pi|_\LL)_p\ne0\qquad
             \text{for every }p\in\LL\cap\mathcal U.
\]
If, in addition, $H$ is $C^{k+1}$ and $\ns$ is $C^k$ on
$\M\cap\mathcal U$, then $\Ns$ is $C^k$ on $\LL\cap\mathcal U$.
If $H$ is also $C^{k+2}$ and $\gradS\ns$ is $C^k$ on
$\M\cap\mathcal U$, then $\gradB\Ns$ is $C^k$ on $\LL\cap\mathcal U$.
\end{proposition}

\begin{proof}
Fix any $p=(t,x)\in\LL\cap\mathcal U$ and choose a continuous unit
normal field $\nwall$ on $H$ near $x$. Transversality and dimension give
\[
 T_x\partial\Sigma(t)=T_x\Sigma(t)\cap T_x H,\qquad
                       \Ns(p)\cdot\nwall(x)\ne0 .
\]
Indeed, the restriction of the functional $v\mapsto v\cdot\nwall(x)$
to $T_x\Sigma(t)$ has kernel $T_x\partial\Sigma(t)$.
Since $\{t\}\times\Sigma(t)\subset\M$ and $\Ns(p)\in T_x\Sigma(t)$,
the vector $(0,\Ns(p))$ lies in $T_p\M$. Consequently
$T_p\M\cap(\R\times T_xH)$ has codimension
one in $T_p\M$. It contains $T_p\LL$, hence equals $T_p\LL$.
The first condition in \eqref{eq:rank} holds by \ass\textup{(ii)},
so there is a vector $(1,v)\in T_p\M$. Thus
\[
 \left(1,\ v-\frac{v\cdot\nwall(x)}{\Ns(p)\cdot\nwall(x)}\Ns(p)\right)
                  \in T_p\LL .
\]
Its time component is $1$, so $\dd(\pi|_\LL)_p$ is onto.
This proves the first assertion.

Theorem~\ref{thm:time} and \eqref{eq:conormal} now give continuity of
$\Ns$ on $\LL\cap\mathcal U$. We choose the sign of $\nwall$ so that
$\Ns(p)\cdot\nwall(x)>0$. This inequality persists in a neighbourhood
of $p$ in $\LL\cap\mathcal U$. Since $\nwall(x)$ is orthogonal to
$T_x\partial\Sigma(t)$, its projection onto $T_x\Sigma(t)$ is a
positive multiple of $\Ns(p)$. With
$P_\Sigma(p)=\Id-\ns(p)\otimes\ns(p)$ we obtain
\begin{equation}\label{eq:wallN}
             \Ns(p)=\frac{P_\Sigma(p)\nwall(x)}
                               {|P_\Sigma(p)\nwall(x)|}.
\end{equation}
For a $C^{k+1}$ wall the local field $\nwall$ is $C^k$.
By \eqref{eq:inv}, the projection $(t,x)\mapsto x$ from
$\LL\cap\mathcal U$ to $H$ is $C^k$ in local coordinates on $H$.
Thus $w(p)=P_\Sigma(p)\nwall(x)$ defines a nonvanishing $C^k$ field
near $p$. By \eqref{eq:wallN}, $\Ns$ is $C^k$ near each point of
$\LL\cap\mathcal U$.

For the last assertion let $\tau\in T_x\partial\Sigma(t)$ and
write $D_\tau$ for differentiation at fixed time. Suppressing
the arguments and putting $A=\gradS\ns$, we obtain
\[
 \begin{aligned}
 D_\tau w &=
 P_\Sigma(\nabla_H\nwall)\tau
 -\big((A\tau)\otimes\ns+\ns\otimes(A\tau)\big)\nwall,\\
 D_\tau\Ns &=\frac{\Id-\Ns\otimes\Ns}{|w|}\,D_\tau w .
 \end{aligned}
\]
Here $\tau$ is tangent to both $\Sigma(t)$ and $H$.
For a $C^{k+2}$ wall the field $\nabla_H\nwall$ is $C^k$.
The coefficients of the displayed linear maps in $\tau$ are
therefore $C^k$ near $p$. Precomposing the second map with the
orthogonal projection $P_\Sigma-\Ns\otimes\Ns$ onto
$T_x\partial\Sigma(t)$ gives the zero extension defining
$\gradB\Ns$. Since $p$ was arbitrary, $\gradB\Ns$ is $C^k$ on
$\LL\cap\mathcal U$.
\end{proof}

For the speed identities let $k=1$ and retain the hypotheses of
the first part of Proposition~\ref{prop:wall}. In particular the
boundary lies locally on $H$ and the intersection is transverse.
Near each $p=(t,x)\in\LL\cap\mathcal U$ we choose the unit normal
$\nwall$ to $H$ so that $\Ns(p)\cdot\nwall(x)>0$.
If locally $H=\partial\Omega$ for a $C^1$ domain $\Omega$ and
$\Sigma(t)$ lies in $\overline\Omega$, then $\nwall=-n_\Omega$,
where $n_\Omega$ is the outward unit normal. Indeed, along a curve
in the section starting at $x$ with right derivative $\Ns(p)$,
a defining function negative in $\Omega$ has nonpositive right
derivative. Thus $\Ns(p)\cdot n_\Omega(x)\le0$, and transversality
excludes equality.

\begin{figure}[!htbp]
\centering
\begin{tikzpicture}[>=Stealth,line cap=round,line join=round,scale=1.15]
  \fill[pattern=north east lines,pattern color=black!45] (-3.6,-0.30) rectangle (3.6,0);
  \draw[thick] (-3.6,0) -- (3.6,0);
  \draw[very thick] (0,0) .. controls (115:0.90) and (-1.35,1.55) .. (-3.0,1.80);
  \draw (25:0.66) arc[start angle=25,end angle=90,radius=0.66];
  \node[font=\footnotesize] at (57:0.90) {$\theta$};
  \draw (115:0.66) arc[start angle=115,end angle=180,radius=0.66];
  \node[font=\footnotesize] at (150:0.92) {$\theta$};
  \draw[->,thick] (0,0) -- (90:1.75) node[above] {$\nwall$};
  \draw[->,thick] (0,0) -- (25:1.75) node[right] {$n_\Sigma$};
  \draw[->,thick] (0,0) -- (115:1.75) node[above left=-3pt] {$\Ns$};
  \draw[->,thick] (0,0) -- (0:1.75) node[above right=0pt,yshift=1.7pt] {$\Nwall$};
  \draw[->,thick] (0,0) -- (270:1.15) node[right=1pt] {$n_\Omega$};
  \fill (0,0) circle (1.5pt);
  \node[above=1pt] at (-2.75,1.78) {$\Sigma(t)$};
  \node at (2.9,1.45) {$\Omega$};
  \node[above,font=\footnotesize] at (-2.9,0) {$\partial\Omega$};
\end{tikzpicture}
\caption{Contact point in the plane normal to $T_x\partial\Sigma(t)$.
The wall is represented by its tangent line. The projection of
$\nwall=-n_\Omega$ onto $T_x\Sigma(t)$ points into $\Sigma(t)$.
The right arc marks the angle between $\ns$ and $\nwall$.
The left arc marks the equal angle between $\Ns$ and $-\Nwall$.}
\label{fig:contact_angle}
\end{figure}
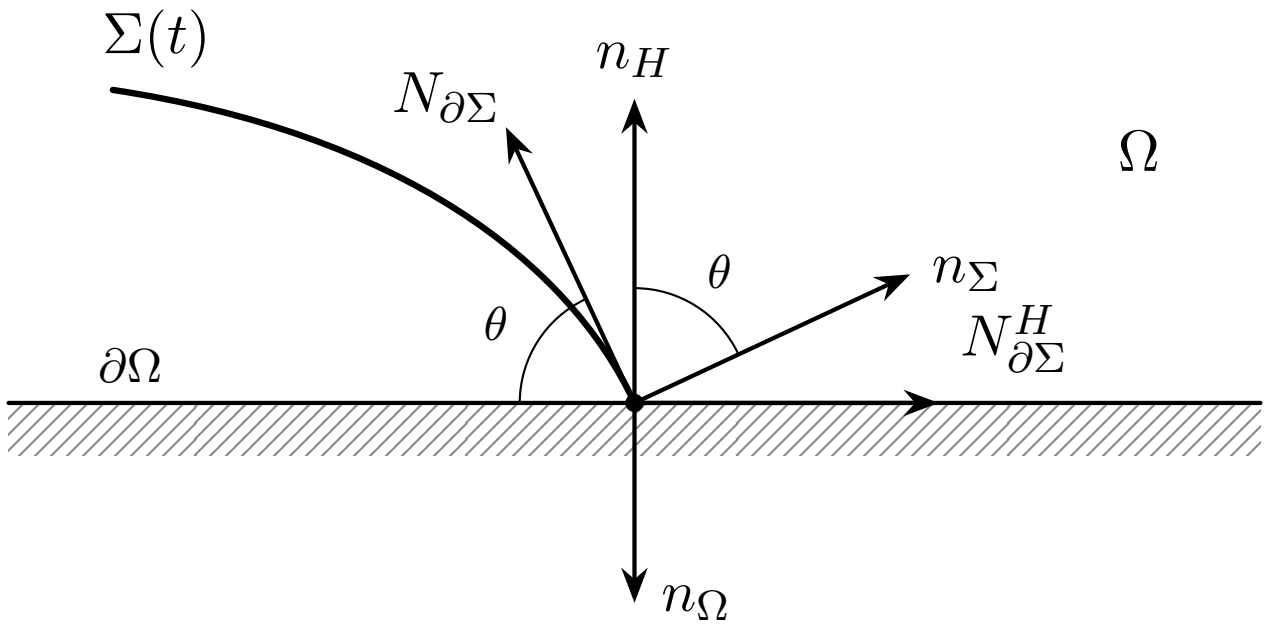

For a continuous choice of $\ns$ we define the contact angle
$\theta(p)\in(0,\pi)$ by $\cos\theta(p)=\ns(p)\cdot\nwall(x)$.
We define the unit co-normal $\Nwall(p)$ of $\partial\Sigma(t)$ in
$H$ as the normalized projection of $\ns(p)$ onto $T_xH$.
Writing $\theta=\theta(p)$, we have
\[
 \Ns(p)=\frac{\nwall(x)-\cos\theta\,\ns(p)}{\sin\theta},
 \qquad \Nwall(p)=\frac{\ns(p)-\cos\theta\,\nwall(x)}{\sin\theta}.
\]
In particular $\Ns(p)\cdot(-\Nwall(p))=\cos\theta$,
cf.\ Figure~\ref{fig:contact_angle}.

In $\R^3$, $\partial\Sigma(t)$ is the contact line. For $n\ge2$ we define
the signed speed of $\partial\Sigma(t)$ in $H$ by
\[
       \Vwall(p)=v_{\LL}\cdot \Nwall(p),
              \qquad (1,v_{\LL})\in T_p\LL .
\]
Two admissible vectors $v_{\LL}$ differ by a tangent vector to
$\partial\Sigma(t)$ by \eqref{eq:kernels}, so their scalar products
with $\Nwall(p)$ agree.
Since $v_{\LL}\in T_xH$, we can write
\[
          v_{\LL}=\Vwall(p)\Nwall(p)+\tau,\qquad
                          \tau\in T_x\partial\Sigma(t).
\]
Using $\Nwall(p)=\sin\theta\,\ns(p)-\cos\theta\,\Ns(p)$, we obtain
\begin{equation}\label{eq:contact}
      \Vs(p)=\sin\theta\,\Vwall(p),\qquad
      \Ws(p)=-\cos\theta\,\Vwall(p).
\end{equation}
For $\theta(p)=\pi/2$ we obtain $\Ws(p)=0$ and $\Vs(p)=\Vwall(p)$.
The first identity in \eqref{eq:contact} relates the normal speed of
the interface to the contact line speed for $n=3$. In the case of
a flat wall it also appears in
\cite[equations~(2.4)--(2.7)]{FKB} and
\cite[equation~(3.8)]{Fricke}.
Replacing $\ns$ by $-\ns$ replaces $\theta$ by $\pi-\theta$ and
changes the signs of $\Nwall$, $\Vwall$ and $\Vs$. Both $\Ns$ and
$\Ws$ are unchanged.

We finally state the kinematic equation mentioned in
Section~\ref{sec:introduction} in the present notation. Let $n=3$,
let $H$ be a plane and $\ns\in C^1(\M;\R^3)$. Let $v_\Sigma$ be a $C^1$
field on $\M\cap\mathcal U$ with values in $\R^3$ such that
$(1,v_\Sigma(p))\in T_p\M$ for every $p\in\M\cap\mathcal U$ and
$(1,v_\Sigma(p))\in T_p\LL$ for every $p\in\LL\cap\mathcal U$. Then
$\Vs=v_\Sigma\cdot\ns$ and, on $\LL$, $\Vwall=v_\Sigma\cdot\Nwall$.
The direction of differentiation in \cite[Theorem~3]{FKB} is
\[
 \tau=-\cos\theta\,\Nwall+\sin\theta\,\nwall=\Ns .
\]
For $p=(t,x)\in\LL\cap\mathcal U$ let $t_{\ds}(p)$ be a unit vector
spanning $T_x\partial\Sigma(t)$, and let $D^\Sigma\theta/Dt$ denote
the derivative of $\theta$ on $\LL$ in the direction
$(1,v_\Sigma)$, that is, along the trajectories of $v_\Sigma$ in the
boundary. With these identifications,
\cite[Remark~4(ii)]{FKB} reads
\begin{equation}\label{eq:kinematic}
 \frac{D^\Sigma\theta}{Dt}
 =\gradS\Vs\cdot\Ns
  +\cos\theta\,\Vwall\,\Ns\cdot(\gradS\ns)\Ns
  -(v_\Sigma\cdot t_{\ds})\,t_{\ds}\cdot(\gradS\ns)\Ns
\end{equation}
on $\LL\cap\mathcal U$. The first term on the right-hand side is the
inward co-normal derivative of the normal speed, which is continuous
on $\LL$ by Proposition~\ref{prop:grad}\textup{(i)}. It depends only
on the family $\Sigma$ and not on the choice of $v_\Sigma$.

\Needspace{22\baselineskip}

\end{document}